\documentclass[leqno,12pt]{amsart}

\usepackage[T1]{fontenc}
\usepackage{mlmodern}

\usepackage{amssymb,mathtools}

\usepackage[margin=1in, top=0.98in, bottom=0.98in]{geometry}
\usepackage{xcolor}
\usepackage{hyperref}
\hypersetup{colorlinks=true,allcolors=blue!60!black}
\usepackage{titlesec}
\titleformat{\section}
  {\normalfont\large\bfseries\centering}{\thesection.}{.3em}{}
\titleformat{\subsection}
  {\normalfont\normalsize\bfseries}{\thesubsection.}{.3em}{}
\titleformat{\subsubsection}
  {\normalfont\normalsize\bfseries}{\thesubsubsection.}{.3em}{}
\titlespacing*{\subsection}{0pt}{2ex plus .5ex}{1ex}
\titlespacing*{\subsubsection}{0pt}{2ex plus .5ex}{1ex}

\newcommand*{\daggerfootnote}[1]{%
  \begingroup
    \renewcommand*{\thefootnote}{\fnsymbol{footnote}}%
    \footnote[2]{#1}%
  \endgroup
}

\AtBeginDocument{}

\usepackage{etoolbox}
\makeatletter
\patchcmd{\@settitle}{\uppercasenonmath\@title}{\Large}{}{}
\patchcmd{\@setauthors}{\MakeUppercase}{}{}{}
\patchcmd{\@setauthors}{\footnotesize}{\large}{}{}
\patchcmd{\HyOrg@maketitle}{\uppercasenonmath\shorttitle}{}{}{}
\patchcmd{\HyOrg@maketitle}{\@nx\MakeUppercase}{}{}{}
\makeatother

\newtheorem{theorem}{Theorem}
\newtheorem{corollary}[theorem]{Corollary}
\newtheorem{proposition}[theorem]{Proposition}
\newtheorem{lemma}[theorem]{Lemma}
\newtheorem{conjecture}{Conjecture}
\theoremstyle{remark}
\newtheorem{remark}[theorem]{Remark}

\numberwithin{equation}{section}

\let\Re\relax
\let\Im\relax
\DeclareMathOperator{\Re}{Re}
\DeclareMathOperator{\Im}{Im}

\newcommand{\D}{D_1}
\newcommand{\Db}{\overline{D}_1}
\newcommand{\C}{\mathbb{C}}
\newcommand{\R}{\mathbb{R}}
\newcommand{\Sph}{\mathbb{S}}
\newcommand{\db}{\partial_{\bar z}}
\newcommand{\abs}[1]{\lvert #1\rvert}
\newcommand{\norm}[1]{\lVert #1\rVert}
\newcommand{\dd}{\,d}
\newcommand{\eps}{\varepsilon}
\newcommand{\op}{\mathcal{T}}
\newcommand{\B}{\mathcal{B}}
\newcommand{\A}{\mathcal{A}}
\newcommand{\Cc}{\mathcal{C}}

\title[Calabi's Conjectures]{Calabi's Conjectures\\for Hypersurfaces}

\author{Niels Martin M{\o}ller}

\address{Niels Martin M{\o}ller\newline
{Department of Mathematical Sciences,
Copenhagen Centre for Geometry and Topology\\
University of Copenhagen, DK-2100 Copenhagen, Denmark} \newline
{\sl Web:} \bf{\url{https://nielsmartinmoller.github.io}}
}
\email{nmoller@math.ku.dk}


\begin{document}

\begin{abstract}
In 1965, Calabi conjectured that all complete smooth minimal hypersurfaces $\Sigma^n$ in $\mathbb{R}^{n+1}$ are unbounded, and if nonflat have unbounded projections on every $(n-1)$-dimensional subspace of $\mathbb{R}^{n+1}$, later known as the Calabi-Yau problem for hypersurfaces. For surfaces, $n=2$, Jorge-Xavier in 1980 and Nadirashvili in 1996 gave counterexamples, via holomorphic functions, but the general hypersurface case has remained open.

For all $n \ge 3$, in this paper we construct complete smooth minimal immersions of $\D \times \Sph^{n-2}$, where $\D \subset \mathbb{R}^2$ is the unit disk, into the unit ball in $\R^{n+1}$, yielding counterexamples to both of Calabi's conjectures.

The most technical of the constructions were discovered with the help of publicly available AI models, and Lean formalization of the results is made available.

\end{abstract}

\maketitle

\section{Introduction}
In 1965, Calabi posed the following two conjectures, the second being stronger:

\begin{conjecture}[{Calabi \cite[p.~170]{Cal66}, Chern \cite[p.~212]{Che66}, Yau \cite[Problem~91]{Yau82}, \cite[p.~360]{Yau00}}]\label{conj:OnkelEugenio}
Let $n \ge 2$, and let $\Sigma^n \subset \R^{n+1}$ be a complete minimal hypersurface. Then:
\begin{enumerate}
\item[(a)] $\Sigma^n$ is unbounded.
\item[(b)] Unless $\Sigma^n$ is flat, its projection on every $(n-1)$-dimensional subspace is unbounded.
\end{enumerate}
\end{conjecture}
For minimal surfaces, that is $n = 2$, both (a) and (b) fail for immersions: In 1980, Jorge and Xavier \cite{JX80} constructed a complete nonflat minimal disk in a slab of $\R^3$, and in 1996 Nadirashvili \cite{Nad96} found a complete minimal disk in the unit ball of $\R^3$. After the early counterexamples, much subsequent work focused on finding stronger conditions to make the conjectures true already in the $n=2$ case, see Remark~\ref{rem:stronger_assumptions} on the work of Colding-Minicozzi \cite{CM08} and Meeks-P\'erez-Ros \cite{MeeksPerezRos2021}.
In all (co)dimensions, these so-called Calabi-Yau problems have been the center of much activity in the past decades, see e.g. \cite{Ala26,AF15,AF19,AlarconForstneric2026,AL13,AryanMcWeeney2026, AryanMcWeeneyTinaglia2026,FMM12,MM05}.

For $n \ge 3$, Calabi's conjectures have nonetheless remained open (see however Remark~\ref{rem:nadirashvili-produkt} concerning (b) for $n=3,4$). In this paper, we settle Conjecture~\ref{conj:OnkelEugenio} in the negative\daggerfootnote{Lean formalization files available at: \textbf{\url{https://nielsmartinmoller.github.io/lean.html}}}:

\begin{theorem}\label{thm:hovedsaetningen}
In all dimensions $n \ge 3$, there exist complete smooth minimal immersions
\[
  \Phi_n : \D \times \Sph^{n-2} \to B_1(0) \subset \R^{n+1}, \qquad
  \D = \{z\in\mathbb{C}: |z| < 1\}.
\]
\end{theorem}

In the proof below, the immersions will have the form $\Phi_n = \Phi$,
\[
  \Phi : \D \times \Sph^{n-2} \to B_1(0) \subset \R^{n+1}, \qquad
  \Phi(z,\omega) = \tfrac{1}{2}\bigl(X_1(z),\, X_2(z),\, (1 + X_3(z))\omega\bigr),
\]
where $X = (X_1, X_2, X_3) : \D \to \R^3$ is smooth and satisfies $X(0) = 0$ and $\abs{X} \le 1/4$ on $\D$, and thus $\abs{\Phi} \le 5/8$.

\begin{corollary}\label{cor:sc}
For every integer $n \ge 3$, there exists a complete smooth minimal immersion of a simply connected $n$-manifold into $B_1(0) \subset \R^{n+1}$, namely $M^n = \D \times \Sph^{n-2}$ for $n \ge 4$ and $\D \times \R$ (diffeomorphic to $\R^3$) for $n = 3$.
\end{corollary}

\begin{remark}\label{rem:conseq}
The complete immersions in Theorem~\ref{thm:hovedsaetningen} and Corollary~\ref{cor:sc} are of course nonflat, and since their images are bounded, they have bounded projections on every subspace of Euclidean space, so they are also counterexamples to the second, stronger conjecture (b) in Conjecture~\ref{conj:OnkelEugenio} for every $n \ge 3$. Their second fundamental forms are also necessarily unbounded: otherwise the Gauss equation would bound the sectional curvatures from below, and Omori's maximum principle \cite[Theorem~A]{Omo67}, applied to the bounded function $\abs{\Phi}^2$, would contradict $\Delta_{g_\Phi}\abs{\Phi}^2 = 2n$, where $\Delta_{g_\Phi}$ is the Laplace--Beltrami operator of the induced metric $g_\Phi$. The fact that complete embedded minimal hypersurfaces with bounded second fundamental form are unbounded is also proved, by a different argument, in \cite[Theorem~3]{AryanMcWeeney2026}.
\end{remark}

\begin{remark}\label{rem:nadirashvili-produkt}
The cases $n=3,4$ in Theorem~\ref{thm:hovedsaetningen} are new for Conjecture~\ref{conj:OnkelEugenio}(a), but not for (b). Indeed, let $\Sigma^2\subset\mathbb{R}^3$ be Nadirashvili's complete bounded immersed smooth minimal
disk~\cite{Nad96}. Then
$\Sigma^2\times\mathbb{R}\subset\mathbb{R}^4$ and
$\Sigma^2\times\mathbb{R}^2\subset\mathbb{R}^5$ are counterexamples to Conjecture~\ref{conj:OnkelEugenio}(b).
More precisely, for every $n\geq 2$, the product
$\Sigma^2\times\mathbb{R}^{n-2}\subset\mathbb{R}^{n+1}$ is a complete nonflat
minimal hypersurface, and its projection on a linear subspace
$V\subset\mathbb{R}^{n+1}$ is bounded if and only if
$V\subset\mathbb{R}^3\times\{0\}$. Such a $V$ with $\dim V=n-1$ exists
precisely when $n-1\leq 3$, that is, when $n\leq 4$.
In particular, this simple product construction doesn't give anything for $n\geq 5$. Curiously, we are not aware of a reference for this simple observation, which must be folklore.
\end{remark}

\begin{remark}\label{rem:stronger_assumptions}
Stronger hypotheses make the conjectures true for $n = 2$:
Embedded complete minimal surfaces of finite topology $\Sigma^2\subset \R^3$, by contrast with Nadirashvili's example, are proper and hence unbounded, as shown in 2004 by Colding and Minicozzi \cite{CM08}, see also Meeks-P\'erez-Ros \cite{MeeksPerezRos2021}. 
Relatedly, Hoffman and Meeks had in 1990 shown their celebrated strong half-space theorem for properly immersed 2-dimensional minimal surfaces \cite{HoffmanMeeks1990}, and a wedge theorem in higher dimensions. The latter was later generalized by Chini and the author to include mean curvature flow translating solitons and ancient solutions \cite{ChiniMoller2019, ChiniMoller2021,Moller2014}. This led to the slab condition (one of the types of allowed convex hull which corresponds to collapsed solutions) becoming central in the asymptotic analysis of such solitons in \cite{GMM-I,GMM-II,GMM-III}.
For every $n \ge 3$, there are also complete embedded minimal hypersurfaces in $\R^{n+1}$ that are not proper, as shown by Aryan and McWeeney \cite{AryanMcWeeney2026}, however bounded examples were not constructed. For complete connected embedded minimal hypersurfaces in $\R^4$ with bounded second fundamental form and finite second Betti number, properness was recently proved by Aryan, McWeeney, and Tinaglia \cite{AryanMcWeeneyTinaglia2026}. The analogous question for complex submanifolds of $\C^N$ goes back to Paul Yang \cite[p.~135]{Yang1977Symp} (see also \cite{Yang1977}). The first examples, by Jones \cite{Jon79}, are complete bounded holomorphic disks: one immersed in $\C^2$, one embedded in $\C^3$, and one properly embedded in the unit ball of $\C^4$. Since such complex submanifolds are minimal, these are complete bounded minimal surfaces of real codimensions $2$, $4$, and $6$, respectively. In the closed manifold setting, we also remind the reader that Yau's general existence conjecture for infinitely many closed minimal hypersurfaces \cite[Problem~88]{Yau82} was settled in ambient dimensions $3 \le n + 1 \le 7$ via min-max theory by Marques-Neves \cite{MN17} and Song \cite{Son23}.
\end{remark}

For the proof of Theorem~\ref{thm:hovedsaetningen}, the construction reduces $O(n-1)$-invariant minimal hypersurfaces in $\R^{n+1}$ to a nonlocal semilinear $\db$-system for a map $u = (a, b) : \D \to \C^2$ (Section~\ref{sec:setup}). The system is nonlocal because the function $t = 1 + X_3$, which up to the factor $\frac{1}{2}$ is the distance to the fixed $2$-plane $\R^2 \times \{0\}$ of the $O(n-1)$-action, enters as a radial integral of a quadratic expression in $u$. It becomes local if $t$ is treated as an additional unknown: the pair $(u, t)$, with $t > 0$ real-valued and $t(0) = 1$, solves a local system in which $\partial_z t = ab$. Here $\db = \frac{1}{2}(\partial_x + i\partial_y)$ and $\partial_z = \frac{1}{2}(\partial_x - i\partial_y)$.

Reductions of this general kind go back to Hsiang and Lawson \cite{HL71}, and have led to numerous results on symmetric minimal and self-shrinking hypersurfaces (e.g.\ \cite{KM14,MMM22}), which in turn have motivated nonsymmetric constructions such as \cite{KKM18}, as well as many uses as barriers for the study of other nonlinear solutions to the flow. Note that in the present construction, the $O(n-1)$-action on $\D \times \Sph^{n-2}$ has cohomogeneity two, thus going beyond the cohomogeneity-one ODE reductions, to a two-dimensional PDE system on the orbit space. In our situation, the resulting equation (see \eqref{eq:dbar_eq} below) is an instance of the generalized Weierstrass representation of surfaces with prescribed mean curvature \cite{Ken79, Kon96, Tai97}, see Remark~\ref{rem:gen_Weier}. 

In a broader context, we note that a cohomogeneity-two symmetry program has also been central in intrinsic Riemannian geometry for constructing and classifying manifolds of (almost) positive sectional curvature, see \cite{GGK14,GSZ06, Ker12,Wil02} and the survey \cite{Zil14}.

To solve our PDE, with the desired geometric properties, at each inductive step of the proof, we add to the solution $u(z)$ a polynomial $\Psi(z)$ of size about $\sqrt{\delta N}$ near $\partial D_1$, which oscillates with frequency $N$ and is concentrated in the region of the disk $D_1$ where $1 - \abs{z}$ is of order $\tfrac{1}{N}$. Here $\delta > 0$ is small, and $N\in\mathbb{N}$ is chosen very large. Denoting the updated solution and profile surface by $u^+$ and $X^+$, we see two effects on the profile surface $X$, whose arc-length element is $\abs{u}^2\abs{dz}$: Firstly, curves near the boundary become longer. On the annulus $\{1 - \tfrac{1}{N} \le \abs{z} \le 1 - \tfrac{1}{2N}\}$, the factor $\abs{u^+}^2$ is now at least of order $\delta N$. Hence every curve that crosses this annulus, from its inner to its outer boundary circle, has length at least a fixed positive multiple of $\delta$. Secondly, the points of the surface move. Due to $X$ being a radial integral of a quadratic expression in $u$, the displacement $X^+ - X$ is at most of order $\delta$. We choose the direction of $\Psi$ such that this displacement is nearly orthogonal to $X$, in the sense that their inner product is at most of order $\delta^2$. The squared distance to the origin then grows only to second order in $\delta$:
\begin{equation}
  \abs{X^+}^2 = \abs{X}^2 + 2\langle X,\, X^+ - X\rangle_{\R} + \abs{X^+ - X}^2 \le \abs{X}^2 + C_*\delta^2.
\end{equation}
Repeating these steps infinitely many times with $\delta = \delta_j$, on disjoint annuli that approach $\partial\D$ and such that later steps barely change $u$ on the earlier annuli, the lengths add up to at least a fixed multiple of $\sum_j \delta_j = \infty$, while the distance to the origin remains bounded since $\sum_j \delta_j^2 < \infty$. In the limit, every curve that leaves all compact subsets of $\D$ must cross all but finitely many of these annuli, and therefore picks up infinite length. The squared distance to the origin, on the other hand, grows by at most a multiple of $\sum_j \delta_j^2$ in total, so the surface remains bounded.

The idea of perturbing nearly orthogonally to the position vector $X$, so that lengths grow to first order in $\delta$ but the squared distance to the origin only to second order, goes back to Nadirashvili \cite{Nad96}. In the $n=2$, i.e.\ holomorphic, setting, versions of this principle were used by Alarc\'on and L\'opez \cite[Lemma~3.1]{AL13} for null curves in $\C^3$ (whose real parts are minimal surfaces in $\R^3$), by Alarc\'on and Forstneri\v c for complex curves \cite[Lemma~5]{AF13} and null curves \cite{AF15}, and by Alarc\'on, Drinovec Drnov\v sek, Forstneri\v c, and L\'opez \cite[Lemma~4.2]{ADFL15}. Our polynomials $\Psi$ are modeled on the explicit perturbations in \cite[Lemma~1, (10)]{AF15} (generalized in \cite[(3.8)--(3.13)]{ADFL15}), except that those have a fixed direction, whereas ours varies along $\partial\D$. Setting $n = 2$ in our context amounts to omitting the rotational factor (that is, setting $k = n - 2 = 0$ in Section~\ref{sec:setup}), which collapses the nonlocal semilinear equation \eqref{eq:dbar_eq} in Section~\ref{sec:setup} to simply the linear Cauchy--Riemann equation $\db u = 0$, for which the radial integral defines a classical conformal minimal disk in $\R^3$. The resulting simplified proof of Nadirashvili's theorem \cite{Nad96} and discussions of its relation to existing constructions are relegated to Section~\ref{sec:n2}, as this reproduces the already-known case.

For $n \ge 3$, holomorphic perturbations no longer automatically produce new solutions, due to the nonlinear nonlocal term on the right-hand side in the equation (see \eqref{eq:dbar_eq} below). A Cauchy right inverse satisfying a weighted estimate, in Section~\ref{sec:inverse}, whose kernel is of the kind introduced by Berndtsson and Andersson \cite{BA82}, corrects the perturbed pair to an exact solution with bounds independent of the preceding step, and zeros of $u$ are then removed on each prescribed compact subdisk, in Section~\ref{sec:perturb}, to complete the construction.

\noindent{}\textbf{AI \& Lean.} The main argument in this paper came about from several months of attempting, with successive generations of publicly available large language models (LLMs) from OpenAI, Anthropic and Google, to construct new minimal hypersurfaces, with the hope of refuting Calabi's conjectures in various formulations. The proof details were first drafted by these models and then extensively rewritten by the author. 

Lean 4 formalization and verification were performed twice, separately by Gemini Neon and Claude Opus 5.5, to get clean Lean code closely matching the proofs in this paper. All files for this can be found at the author's GitHub page (see URL in the address field).

\noindent{}\textbf{Acknowledgments.}
The author was supported by DFF Sapere Aude 7027-00110B, by Carlsberg Foundation Semper Ardens CF21-0680 and by CPH-GEOTOP-DNRF151. The author is thankful to Google Antigravity and Anthropic for their free upgrades to higher-usage accounts under their community programs for science professors.

\section{Equations for the \texorpdfstring{$O(n-1)$}{O(n-1)}-Symmetric Ansatz}\label{sec:setup}

Throughout, we write $z = x + iy \in \C$ and for the well-known ``d-bar operator'', we write $\db = \frac{1}{2}(\partial_x + i\partial_y)$. For the open disks in $\mathbb{C}$, we use the notation
\[
  D_r(z_0) = \{z \in \C : \abs{z - z_0} < r\}, \qquad
  D_r = D_r(0).
\]
We denote the Euclidean inner product on $\R^d$ by $\langle v, w\rangle_{\R} = \sum_{\ell=1}^d v_\ell w_\ell$, the Hermitian inner product on $\C^d$ by $\langle v, w\rangle_{\C} = \sum_{\ell=1}^d v_\ell \bar w_\ell$, and the associated norms by $\abs{\cdot}$. For continuous maps on $\Db$, if no other domains are specified, $\norm{f}_\infty = \sup_{\Db}\abs{f}$. Under the identification $\R^{n+1} = \R^2 \times \R^{n-1}$, we write $(x_1, x_2, x') \in \R^{n+1}$ for $x_1, x_2 \in \R$ and $x' \in \R^{n-1}$, with $O(n-1)$ acting orthogonally on the second factor.

Let $\Phi : \Sigma^n \to \R^{n+1}$ be a smooth immersion of a connected $n$-manifold, let $g = \Phi^*\delta$ be the metric on $\Sigma^n$ induced by the Euclidean metric on $\R^{n+1}$, and let $\boldsymbol{\nu}$ be a local unit normal field. In local coordinates on $\Sigma^n$, the second fundamental form and the mean curvature with respect to $\boldsymbol{\nu}$ are
\begin{equation}\label{eq:meancurv}
  \mathrm{II}_{ij} = \langle \partial_i\partial_j\Phi,\, \boldsymbol{\nu}\rangle_{\R}, \qquad
  H = \frac{1}{n}\operatorname{tr}_g \mathrm{II} = \frac{1}{n}\sum_{i,j=1}^n g^{ij}\,\mathrm{II}_{ij}.
\end{equation}
Thus $H$ is the average of the principal curvatures, and a round sphere of radius $\rho$ has $H = 1/\rho$ with respect to its inner unit normal. Equivalently, $\Delta_g\Phi = nH\boldsymbol{\nu}$, where $\Delta_g$ is the Laplace--Beltrami operator of $g$. The immersion $\Phi$ is called minimal if $H \equiv 0$, a condition that does not depend on the choice of $\boldsymbol{\nu}$. It is called complete if $\Sigma^n$ is a complete metric space with the distance $d_g(p, q)$, defined as the infimum of the $g$-lengths of all piecewise $C^1$ curves from $p$ to $q$.

Fix an integer $k \ge 1$ ($n = k + 2 \ge 3$). For a point $\xi = (a, b) \in \C^2$, define
\begin{align}\label{eq:quantities}
  F(\xi) &= \bigl(a^2 - b^2,\, i(a^2 + b^2),\, 2ab\bigr) \in \C^3, \\
  M(\xi) &= \bigl(2\Re(\bar a b),\, 2\Im(\bar a b),\, \abs{b}^2 - \abs{a}^2\bigr) \in \R^3, \\
  G_k(\xi) &= \tfrac{k}{4}\bigl(\abs{b}^2 - \abs{a}^2\bigr)(\bar b, -\bar a) \in \C^2.
\end{align}
For any continuous map $u: \D \to \C^2$ (or $u \in C(\Db, \C^2)$), set
\begin{equation}\label{eq:radial}
  X_u(z) = \Re\int_0^1 z F\bigl(u(sz)\bigr)\dd s, \qquad
  t_u(z) = 1 + (X_u)_3(z), \qquad
  Q_k(u)(z) = \frac{G_k(u(z))}{t_u(z)},
\end{equation}
where $Q_k(u)$ is defined whenever $t_u > 0$. A solution on $\D$ (respectively, on $\Db$) is a continuous map $u \in C(\D, \C^2)$ with $t_u > 0$ on $\D$ (respectively, $u \in C(\Db, \C^2)$ with $t_u > 0$ on $\Db$) satisfying weakly the nonlocal system of partial differential equations
\begin{equation}\label{eq:dbar_eq}
  \db u = Q_k(u).
\end{equation}
Here and below, for an open set $\Omega \subset \C$ and $v, f \in C(\Omega, \C^2)$, the equation $\db v = f$ is understood weakly, that is,
\begin{equation}\label{eq:weak}
  -\int_\Omega v\,\db\varphi\dd A = \int_\Omega f\varphi\dd A \qquad \text{for all } \varphi \in C_c^\infty(\Omega),
\end{equation}
where $dA$ denotes planar Lebesgue measure and $C_c^\infty(\Omega)$ is the space of smooth complex-valued functions with compact support in $\Omega$.

These definitions have the following geometric meaning, which is made precise in Proposition~\ref{prop:geom} below. When $u$ solves \eqref{eq:dbar_eq}, the map $X_u$ parametrizes a surface in $\R^3$ with $\partial_x X_u - i\partial_y X_u = F(u)$ and, where $u \ne 0$, unit normal $M(u)/\abs{u}^2$, which we call the profile surface. Rotating the translated surface $\bigl((X_u)_1, (X_u)_2, t_u\bigr)$ by $O(k + 1)$ gives a hypersurface, i.e. a codimension one immersed submanifold, in $\R^{k+3} = \R^2 \times \R^{k+1}$, with $t_u$ as the distance to the fixed $2$-plane $\R^2 \times \{0\}$ of the $O(k + 1)$-action, and \eqref{eq:dbar_eq} expresses that this $n$-dimensional hypersurface is minimal in $\mathbb{R}^{n+1}$.

\begin{remark}\label{rem:gen_Weier}
Equation~\eqref{eq:dbar_eq} reads $\db a = \frac{k}{4t_u}(\abs{b}^2 - \abs{a}^2)\bar b$, $\db b = -\frac{k}{4t_u}(\abs{b}^2 - \abs{a}^2)\bar a$. This is the the system of equations for the generalized Weierstrass representation \cite{Ken79, Kon96, Tai97} (see also \cite[Theorem~1 and Proposition~1]{Tai06}) with real potential $\frac{1}{2}H\abs{u}^2 = \frac{k}{4t_u}(\abs{b}^2 - \abs{a}^2)$, where $H$ is the mean curvature of the profile surface $X_u$ on $\{u \ne 0\}$ with respect to $\boldsymbol{\nu} = M(u)/\abs{u}^2$, normalized by $\Delta X_u = 2H\abs{u}^4\boldsymbol{\nu}$. Minimality of $\Phi_u$ is the condition $2H = k\nu_3/t_u$, i.e., the singular minimal surface equation with parameter $\alpha = k$ (cf.\ \cite[(3)--(4)]{DG21} for $\alpha = 1$). Equivalently, after the translation $x_3 \mapsto 1 + x_3$, the profile surface is minimal in $\R^2 \times (0, \infty)$ for the metric $x_3^k\abs{dx}^2$, in accordance with the reduction principle of \cite[Theorem~2]{HL71}.
\end{remark}

We now record some identities and estimates for the quantities listed above, which we will be needing later, including some Lipschitz estimates:

\begin{lemma}\label{lem:poly}
\leavevmode
\begin{enumerate}
\item[(a)] For all $\xi \in \C^2$ and $\zeta \in \C$,
\begin{equation}\label{eq:alg}
  \langle F(\xi), \overline{F(\xi)}\rangle_{\C} = 0, \quad
  \abs{F(\xi)}^2 = 2\abs{\xi}^4, \quad
  \abs{M(\xi)} = \abs{\xi}^2, \quad
  \langle F(\xi), M(\xi)\rangle_{\C} = 0,
\end{equation}
and hence
\[
  \abs{\Re(\zeta F(\xi))} = \abs{\zeta}\abs{\xi}^2, \qquad
  \langle \Re(\zeta F(\xi)),\, M(\xi)\rangle_{\R} = 0.
\]
\item[(b)] For all $\xi, \xi' \in \C^2$,
\begin{align}
  \abs{F(\xi) - F(\xi')} &\le \sqrt{2}\,(\abs{\xi} + \abs{\xi'})\abs{\xi - \xi'}, \label{eq:Fdiff}\\
  \abs{F(\xi + \xi') - F(\xi) - F(\xi')} &\le 2\sqrt{2}\,\abs{\xi}\,\abs{\xi'}, \label{eq:Fcross}\\
  \abs{G_k(\xi')} \le \tfrac{k}{4}\abs{\xi'}^3, \qquad
  \abs{G_k(\xi) - G_k(\xi')} &\le \tfrac{3k}{8}(\abs{\xi}^2 + \abs{\xi'}^2)\abs{\xi - \xi'}. \label{eq:Gdiff}
\end{align}
\item[(c)] For $v, w \in C(\Db, \C^2)$ and $z = r e^{i\theta} \in \Db$ ($r \ge 0$, $\theta \in \R$),
\begin{equation}\label{eq:tdiff}
  \abs{t_v(z) - t_w(z)} \le \abs{X_v(z) - X_w(z)}
  \le \sqrt{2}\int_0^r \bigl(\abs{v(s e^{i\theta})} + \abs{w(s e^{i\theta})}\bigr)\abs{v(s e^{i\theta}) - w(s e^{i\theta})}\dd s.
\end{equation}
At every $z \in \Db$ where $t_v(z), t_w(z) \ge 1/2$,
\begin{equation}\label{eq:Qdiff}
  \abs{Q_k(v)(z) - Q_k(w)(z)}
  \le k\Bigl(\bigl(\abs{v(z)}^2 + \abs{w(z)}^2\bigr)\abs{v(z) - w(z)} + \abs{w(z)}^3\abs{t_v(z) - t_w(z)}\Bigr).
\end{equation}
\end{enumerate}
\end{lemma}

\begin{proof}
(a) The identities in \eqref{eq:alg} follow by direct calculation, where $M(\xi) \in \R^3$ is regarded as a vector in $\C^3$ and $\langle F(\xi), \overline{F(\xi)}\rangle_{\C} = \sum_{\ell=1}^3 F_\ell(\xi)^2$. Write $F(\xi) = U - iV$ with $U, V \in \R^3$, so that $\overline{F(\xi)} = U + iV$ and
\[
  \langle F(\xi), \overline{F(\xi)}\rangle_{\C} = \abs{U}^2 - \abs{V}^2 - 2i\langle U, V\rangle_{\R}.
\]
By the first identity in \eqref{eq:alg}, this is zero, so $\langle U, V\rangle_{\R} = 0$ and $\abs{U} = \abs{V}$. Since $\abs{U}^2 + \abs{V}^2 = \abs{F(\xi)}^2 = 2\abs{\xi}^4$, we get $\abs{U} = \abs{V} = \abs{\xi}^2$. As $\Re(\zeta F(\xi)) = (\Re\zeta)U + (\Im\zeta)V$, it follows that $\abs{\Re(\zeta F(\xi))} = \abs{\zeta}\abs{\xi}^2$. Since $M(\xi) \in \R^3$ satisfies $\overline{M(\xi)} = M(\xi)$, we also obtain
\[
  \langle\Re(\zeta F(\xi)),\, M(\xi)\rangle_{\R} = \Re\bigl(\zeta\langle F(\xi), M(\xi)\rangle_{\C}\bigr) = 0.
\]

(b) Write $\xi = (a, b)$ and $\xi' = (a', b')$ in $\C^2$, and introduce the symmetric $\C$-bilinear form $F_2$,
\[
  F_2(\xi, \xi') = \bigl(a a' - b b',\, i(a a' + b b'),\, a b' + b a'\bigr),
\]
so that $F_2(\xi, \xi) = F(\xi)$. Using $\abs{a b' + b a'}^2 \le 2\abs{a b'}^2 + 2\abs{b a'}^2$, we have
\[
  \abs{F_2(\xi, \xi')}^2 = 2\abs{a a'}^2 + 2\abs{b b'}^2 + \abs{a b' + b a'}^2 \le 2\abs{\xi}^2\abs{\xi'}^2,
\]
and hence $\abs{F_2(\xi, \xi')} \le \sqrt{2}\,\abs{\xi}\,\abs{\xi'}$. Then \eqref{eq:Fdiff} and \eqref{eq:Fcross} follow from $F(\xi) - F(\xi') = F_2(\xi + \xi', \xi - \xi')$ and $F(\xi + \xi') - F(\xi) - F(\xi') = 2F_2(\xi, \xi')$.

For $G_k$, since $\abs{\abs{b}^2 - \abs{a}^2} \le \abs{\xi}^2$ and $\abs{(\bar b, -\bar a)} = \abs{\xi}$, we have $\abs{G_k(\xi')} \le \frac{k}{4}\abs{\xi'}^3$. Applying Cauchy--Schwarz and the triangle inequality in $\R^2$ to the vectors $(\abs{b} + \abs{b'}, \abs{a} + \abs{a'})$ and $(\abs{b - b'}, \abs{a - a'})$ yields
\[
  \abs{(\abs{b}^2 - \abs{a}^2) - (\abs{b'}^2 - \abs{a'}^2)}
  \le (\abs{b} + \abs{b'})\abs{b - b'} + (\abs{a} + \abs{a'})\abs{a - a'}
  \le (\abs{\xi} + \abs{\xi'})\abs{\xi - \xi'}.
\]
Using $\abs{\xi}\abs{\xi'} \le \frac{1}{2}(\abs{\xi}^2 + \abs{\xi'}^2)$ then gives
\begin{align*}
  \tfrac{4}{k}\abs{G_k(\xi) - G_k(\xi')}
  &\le \abs{\abs{b}^2 - \abs{a}^2}\,\abs{(\bar b - \bar b',\, \bar a' - \bar a)}
       + \abs{(\abs{b}^2 - \abs{a}^2) - (\abs{b'}^2 - \abs{a'}^2)}\,\abs{(\bar b', -\bar a')} \\
  &\le \bigl(\abs{\xi}^2 + (\abs{\xi} + \abs{\xi'})\abs{\xi'}\bigr)\abs{\xi - \xi'}
   \le \tfrac{3}{2}(\abs{\xi}^2 + \abs{\xi'}^2)\abs{\xi - \xi'},
\end{align*}
proving \eqref{eq:Gdiff}.

(c) Substituting $s \mapsto s/r$ in \eqref{eq:radial} (trivially for $r = 0$) and applying \eqref{eq:Fdiff} gives \eqref{eq:tdiff}. Where $t_v(z), t_w(z) \ge 1/2$, we have $t_v(z)^{-1} \le 2$ and $(t_v(z) t_w(z))^{-1} \le 4$, so \eqref{eq:Gdiff} yields \eqref{eq:Qdiff} via
\[
  \abs{Q_k(v)(z) - Q_k(w)(z)}
  \le \frac{\abs{G_k(v(z)) - G_k(w(z))}}{t_v(z)} + \frac{\abs{G_k(w(z))}\,\abs{t_v(z) - t_w(z)}}{t_v(z) t_w(z)}. \qedhere
\]
\end{proof}

For any continuous compactly supported map $g \in C_c(\C, \C^2)$, define the planar Cauchy transform componentwise by
\[
  (\Cc g)(z) = \frac{1}{\pi}\int_{\C} \frac{g(\zeta)}{z - \zeta}\dd A(\zeta).
\]
For smooth compactly supported functions, the Cauchy--Pompeiu formula reads
\begin{equation}\label{eq:cp}
  \Cc(\db\psi) = \psi \qquad \textrm{for}\quad \psi \in C_c^\infty(\C) \text{ (or } \psi \in C_c^\infty(\C, \C^2)).
\end{equation}
We include the short proof, since this is the only input from the classical theory of the inhomogeneous $\db$-equation that we use. In polar coordinates $\zeta = z + r e^{i\theta}$ about $z$, we have $\db = \frac{1}{2} e^{i\theta}\bigl(\partial_r + \frac{i}{r}\partial_\theta\bigr)$, and the $\partial_\theta$-term integrates to zero over each circle, so
\[
  \Cc(\db\psi)(z)
  = -\lim_{\rho \searrow 0}\frac{1}{2\pi}\int_0^{2\pi}\int_\rho^\infty \partial_r\bigl(\psi(z + r e^{i\theta})\bigr)\dd r\dd\theta
  = \lim_{\rho \searrow 0}\frac{1}{2\pi}\int_0^{2\pi}\psi(z + \rho e^{i\theta})\dd\theta
  = \psi(z).
\]

To control the behavior of solutions uniformly across families, we use the following quantitative interior H{\"o}lder estimate and smoothness result:

\begin{lemma}\label{lem:interior_Holder}
\leavevmode
\begin{enumerate}
\item[(a)] Let $0 < R < r < 1$. There exists $C_{R,r} > 0$ such that if $v, f \in C(D_r, \C^2)$ are bounded and satisfy $\db v = f$ in the distributional sense, then
\begin{equation}\label{eq:holder}
  \abs{v(z) - v(z')} \le C_{R,r}\bigl(\norm{v}_{L^\infty(D_r)} + \norm{f}_{L^\infty(D_r)}\bigr)\abs{z - z'}^{3/4}
  \qquad (z, z' \in \overline{D}_R).
\end{equation}
\item[(b)] Every solution $u \in C(\D, \C^2)$ of \eqref{eq:dbar_eq} lies in $C^\infty(\D, \C^2)$.
\end{enumerate}
\end{lemma}

The proof of Lemma~\ref{lem:interior_Holder} is given in the \hyperref[app:reg]{Appendix}.

\begin{proposition}\label{prop:geom}
Let $u = (a, b)$ be a solution of \eqref{eq:dbar_eq} on $\D$. Then $\partial_x X_u - i\partial_y X_u = F(u)$ and
\[
  \Delta X_u = \frac{k}{t_u}\bigl(\abs{b}^2 - \abs{a}^2\bigr) M(u)
\]
on $\D$. On $\{z \in \D : u(z) \ne 0\} \times \Sph^k$, the map
\[
  \Phi_u(z, \omega) = \bigl((X_u)_1(z),\, (X_u)_2(z),\, t_u(z)\omega\bigr) \in \R^{k+3}
\]
is a smooth minimal immersion with induced metric
\begin{equation}\label{eq:metrik}
  g = \abs{u}^4\abs{dz}^2 + t_u^2 g_{\Sph^k},
\end{equation}
where $\abs{dz}^2 = dx^2 + dy^2$. If moreover $u$ is a solution on $\Db$, then the $2\pi$-periodic boundary curve $\theta \mapsto X_u(e^{i\theta})$ lies in $C^1(\Sph^1, \R^3)$ (identifying $\Sph^1 = \{e^{i\theta} : \theta \in \R\}$), and
\begin{equation}\label{eq:radialspeed}
  \abs{X_u(r e^{i\theta}) - X_u(e^{i\theta})} \le \norm{u}_\infty^2(1 - r)
  \qquad (0 \le r \le 1,\; \theta \in \R).
\end{equation}
\end{proposition}

\begin{proof}
By Lemma~\ref{lem:interior_Holder}(b), $u \in C^\infty(\D, \C^2)$. Equation~\eqref{eq:dbar_eq} reads
\[
  \db a = \frac{k}{4t_u}\bigl(\abs{b}^2 - \abs{a}^2\bigr)\bar b, \qquad
  \db b = -\frac{k}{4t_u}\bigl(\abs{b}^2 - \abs{a}^2\bigr)\bar a.
\]
By the product rule for $\db$,
\[
  \db F(u) = \frac{k}{2t_u}\bigl(\abs{b}^2 - \abs{a}^2\bigr)\bigl(a\bar b + b\bar a,\, i(a\bar b - b\bar a),\, \abs{b}^2 - \abs{a}^2\bigr)
  = \frac{k}{2t_u}\bigl(\abs{b}^2 - \abs{a}^2\bigr) M(u) \in \R^3.
\]
Writing $F(u) = U - iV$ with $U, V \in C^\infty(\D, \R^3)$, we have
\[
  2\db F(u) = (\partial_xU + \partial_yV) + i(\partial_yU - \partial_xV),
\]
and since $\db F(u)$ is real by the previous formula, comparing real and imaginary parts gives $\partial_yU = \partial_xV$ and $\partial_xU + \partial_yV = \frac{k}{t_u}(\abs{b}^2 - \abs{a}^2) M(u)$. Differentiating $X_u(x, y) = \int_0^1 \bigl(xU(sx, sy) + yV(sx, sy)\bigr)\dd s$ and substituting $\partial_xV = \partial_yU$ gives
\[
  \partial_x X_u(x, y) = \int_0^1 \frac{d}{ds}\bigl(s\,U(sx, sy)\bigr)\dd s = U(x, y),
\]
and similarly $\partial_y X_u = V$. Thus $\partial_x X_u - i\partial_y X_u = F(u)$, $\Delta X_u = \partial_xU + \partial_yV = \frac{k}{t_u}(\abs{b}^2 - \abs{a}^2) M(u)$, and since $t_u = 1 + (X_u)_3$, the partial derivatives of $t_u$ coincide with those of $(X_u)_3$.

Fix $(z, \omega)$ with $u(z) \ne 0$, and let $\boldsymbol{e}_1, \dots, \boldsymbol{e}_k$ be an orthonormal basis of $T_\omega \Sph^k \subset \R^{k+1}$. Writing $U = (U_1, U_2, U_3)$ and $V = (V_1, V_2, V_3)$, we have
\[
  \partial_x\Phi_u = (U_1, U_2, U_3\omega), \qquad
  \partial_y\Phi_u = (V_1, V_2, V_3\omega), \qquad
  d\Phi_u(0, \boldsymbol{e}_j) = (0, 0, t_u \boldsymbol{e}_j)
\]
for $1 \le j \le k$ (where $0 \in T_z\D$ on the left). Since $\abs{\omega} = 1$, $\langle\boldsymbol{e}_j, \omega\rangle_{\R} = 0$, $\langle\boldsymbol{e}_j, \boldsymbol{e}_\ell\rangle_{\R} = \delta_{j\ell}$, and $U, V$ are orthogonal of length $\abs{u}^2$ by Lemma~\ref{lem:poly}(a), these $k + 2$ tangent vectors are mutually orthogonal with squared lengths $\abs{u}^4, \abs{u}^4, t_u^2, \dots, t_u^2$. Hence $\Phi_u$ is an immersion with induced metric \eqref{eq:metrik}.

Putting $\boldsymbol{\nu} = M(u)/\abs{u}^2 = (\nu_1, \nu_2, \nu_3)$, Lemma~\ref{lem:poly}(a) shows that $\boldsymbol{\nu}_\Phi(z, \omega) = (\nu_1, \nu_2, \nu_3\omega) \in \R^{k+3}$ is a unit normal to $\Phi_u$. Along each unit-speed great circle $\alpha_j(\tau) = \cos\tau\,\omega + \sin\tau\,\boldsymbol{e}_j$ in $\Sph^k$, the curve $\tau \mapsto \Phi_u(z, \alpha_j(\tau))$ has speed $t_u$ and ambient acceleration $(0, 0, -t_u\omega)$ at $\tau = 0$.

We compute the trace of the second fundamental form $\mathrm{II}$ (with respect to $\boldsymbol{\nu}_\Phi$) in the orthonormal frame $\{\abs{u}^{-2}\partial_x\Phi_u,\, \abs{u}^{-2}\partial_y\Phi_u,\, t_u^{-1}d\Phi_u(0, \boldsymbol{e}_j)\}$. Since $\abs{\omega} = 1$, we have $\langle\partial_{xx}\Phi_u + \partial_{yy}\Phi_u, \boldsymbol{\nu}_\Phi\rangle_{\R} = \langle\Delta X_u, \boldsymbol{\nu}\rangle_{\R}$. Therefore
\begin{align*}
  \operatorname{tr}_g \mathrm{II}
  &= \frac{\langle \partial_{xx}\Phi_u + \partial_{yy}\Phi_u, \boldsymbol{\nu}_\Phi\rangle_{\R}}{\abs{u}^4}
    + \sum_{j=1}^k \frac{\langle(0, 0, -t_u\omega), \boldsymbol{\nu}_\Phi\rangle_{\R}}{t_u^2} \\
  &= \frac{\langle\Delta X_u, \boldsymbol{\nu}\rangle_{\R}}{\abs{u}^4} - \frac{k \nu_3}{t_u}
  = \frac{k(\abs{b}^2 - \abs{a}^2)}{\abs{u}^2 t_u} - \frac{k(\abs{b}^2 - \abs{a}^2)}{\abs{u}^2 t_u} = 0,
\end{align*}
so $\Phi_u$ is minimal.

Finally, suppose that $u \in C(\Db, \C^2)$ solves \eqref{eq:dbar_eq}. Then $X_u \in C(\Db, \R^3)$ by \eqref{eq:radial}. Along any $C^1$ curve $z(\tau)$ in $\D$, the chain rule and $\partial_x X_u - i\partial_y X_u = F(u)$ give $\frac{d}{d\tau} X_u(z(\tau)) = \Re\bigl(z'(\tau) F(u(z(\tau)))\bigr)$. For $0 \le r < \hat{r} < 1$, integrating along $s \mapsto s e^{i\theta}$ over $[r, \hat{r}]$ and letting $\hat{r} 
\nearrow 1$ yields
\[
  X_u(e^{i\theta}) - X_u(r e^{i\theta}) = \int_r^1 \Re\bigl(e^{i\theta} F(u(s e^{i\theta}))\bigr)\dd s,
\]
which implies \eqref{eq:radialspeed} by Lemma~\ref{lem:poly}(a). Similarly, for $0 \le r < 1$,
\[
  X_u(r e^{i\theta}) - X_u(r) = \int_0^\theta r\Re\bigl(i e^{i\vartheta} F(u(r e^{i\vartheta}))\bigr)\dd\vartheta.
\]
Since $F \circ u$ is uniformly continuous on $\Db$, we may let $r \nearrow 1$ in this formula, which shows that $\theta \mapsto X_u(e^{i\theta})$ is $C^1$ on $\Sph^1$.
\end{proof}

\section{Right Inverses for \texorpdfstring{$\db$}{d-bar} in Weighted Spaces}\label{sec:inverse}

In this section, we construct right inverses of $\db$, that is, linear operators $\op$ and $\op^0$ with $\db(\op f) = \db(\op^0 f) = f$, and bound them in norms adapted to the places where $1 - \abs{z}$ is of order $1/N$. For nonholomorphic systems, high-frequency perturbations of the form $z^N V(z)$ have previously been corrected via Cauchy-type right inverses and integral equations by Coupet, Sukhov, and Tumanov \cite[Theorem~4.1]{CST09} (for $J$-holomorphic discs) and Drinovec Drnov\v sek and Kuzman \cite[Lemma~2.3]{DDK25} (for linear Pascali systems), exploiting $\norm{z^N}_{L^p(\D)} \to 0$ for $p > 2$. Because our perturbations carry an extra factor $\sqrt{\delta N}$ for which $\norm{\sqrt{N}\,z^N}_{L^p(\D)} = \sqrt{N}\bigl(2\pi/(Np + 2)\bigr)^{1/p} \to \infty$ ($2 < p < \infty$), those $L^p$ estimates do not carry over directly and we instead work in weighted supremum norms.

For $\lambda \ge 1$ and an integer $N \ge 1$, set
\begin{equation}
  E(z) = e^{-\lambda(1 - \abs{z}^2)}, \qquad
  W(z) = \frac{e^{-\lambda(1 - \abs{z}^2)}}{\bigl(1 + N(1 - \abs{z}^2)\bigr)^2},
\end{equation}
and define the weighted supremum norms on $C(\Db, \C^2)$ by
\[
  \norm{f}_E = \sup_{\Db}\frac{\abs{f(z)}}{E(z)}, \qquad
  \norm{f}_W = \sup_{\Db}\frac{\abs{f(z)}}{W(z)}.
\]
Since $E$ and $W$ are radial on $\Db$, we also write $E(r) = E(r e^{i\theta})$ and $W(r) = W(r e^{i\theta})$ for $r \in [0, 1]$. Both weights are continuous and positive on the compact set $\Db$, hence bounded above and below by positive constants. Therefore $\norm{\cdot}_E$ and $\norm{\cdot}_W$ are equivalent to $\norm{\cdot}_\infty$, and $C(\Db, \C^2)$ is again a Banach space with each of these weighted norms.

Define the kernel $\mathcal{K}$, with weight factors in the sense of \cite{BA82}, by
\begin{equation}
  \mathcal{K}(z, \zeta) = e^{2\lambda\bar\zeta(z - \zeta)}\left(\frac{1 + N(1 - \abs{\zeta}^2)}{1 + N(1 - z\bar\zeta)}\right)^4
\end{equation}
and componentwise integral operators on $C(\Db, \C^2)$:
\begin{gather*}  
   (\op f)(z) = \frac{1}{\pi}\int_{\D}\frac{\mathcal{K}(z, \zeta)}{z - \zeta} f(\zeta)\dd A(\zeta),
  \qquad
  (\op^0 f)(z) = \frac{1}{\pi}\int_{\D}\frac{e^{2\lambda\bar\zeta(z - \zeta)}}{z - \zeta} f(\zeta)\dd A(\zeta).
\end{gather*}
The dependence of $E, W, \mathcal{K}, \op, \op^0$ on $\lambda$ and $N$ will usually be suppressed from the notation.

We are now ready to state and prove the main lemma on solvability of the $\db$-equation in these weighted spaces:

\begin{lemma}\label{lem:inverse}
Let $\lambda \ge 1$ and $N \ge 1$.
\begin{enumerate}
\item[(a)] Both $\op$ and $\op^0$ map $C(\Db, \C^2)$ into itself and satisfy $\db(\op f) = \db(\op^0 f) = f$ in the sense of distributions.
\item[(b)] For every $f \in C(\Db, \C^2)$ and all $M_1, M_2 \ge 0$,
\begin{equation}\label{eq:vaegtede_rum}
  \abs{f} \le M_1 W + M_2 W^3 \quad\Longrightarrow\quad \norm{\op f}_W \le \frac{2M_1}{\sqrt{\lambda}} + \frac{8M_2}{N},
\end{equation}
and $\norm{\op^0 f}_E \le 2\lambda^{-1/2}\norm{f}_E$.
\item[(c)] For every $r \in [0, 1]$,
\begin{equation}\label{eq:radw}
  \int_0^r W(s)\dd s \le \min\bigl\{W(r),\, N^{-1}\bigr\}, \qquad
  \int_0^r W(s)^2\dd s \le \frac{W(r)}{N}.
\end{equation}
\end{enumerate}
\end{lemma}

\begin{proof}
(a) Let $f \in C(\Db, \C^2)$. If $\abs{z} < 1 + 1/N$ and $\abs{\zeta} \le 1$, then $\abs{z\bar\zeta} < 1 + 1/N$, and hence
\[
  \Re\bigl(1 + N(1 - z\bar\zeta)\bigr) \ge 1 + N\bigl(1 - \abs{z\bar\zeta}\bigr) > 0,
\]
so the denominator in $\mathcal{K}(z, \zeta)$ does not vanish. Thus $\mathcal{K}$ is smooth on $\Db \times \Db$ and holomorphic in $z$ on $D_{1 + 1/N}$ with $\mathcal{K}(\zeta, \zeta) = 1$. To see that $\op f$ is continuous, we truncate the singularity: for $\eps > 0$, the function $\kappa_\eps(w) = \bar w/\max\{\abs{w}, \eps\}^2$ is continuous on $\C$ and equals $1/w$ for $\abs{w} \ge \eps$, so
\[
  (\op_\eps f)(z) = \frac{1}{\pi}\int_{\D}\mathcal{K}(z, \zeta)\,\kappa_\eps(z - \zeta) f(\zeta)\dd A(\zeta)
\]
lies in $C(\Db, \C^2)$, as its integrand is uniformly continuous on $\Db \times \Db$. Since $\abs{\frac{1}{w} - \kappa_\eps(w)} \le \frac{1}{\abs{w}}$ for $0 < \abs{w} < \eps$,
\[
  \abs{(\op f)(z) - (\op_\eps f)(z)}
  \le \frac{1}{\pi}\sup_{\Db \times \Db}\abs{\mathcal{K}}\,\norm{f}_\infty\int_{D_\eps}\frac{\dd A(w)}{\abs{w}}
  = 2\eps\sup_{\Db \times \Db}\abs{\mathcal{K}}\,\norm{f}_\infty
  \qquad (z \in \Db).
\]
Hence $\op_\eps f \to \op f$ uniformly on $\Db$ as $\eps \searrow 0$, and $\op f \in C(\Db, \C^2)$.

For any $\varphi \in C_c^\infty(\D)$, Fubini's theorem, $\db\bigl(\mathcal{K}(z, \zeta)\varphi(z)\bigr) = \mathcal{K}(z, \zeta)\db\varphi(z)$ (by holomorphicity in $z$), and the Cauchy--Pompeiu formula \eqref{eq:cp} applied to $z \mapsto \mathcal{K}(z, \zeta)\varphi(z) \in C_c^\infty(\D)$ give
\begin{align*}
  -\int_{\D} (\op f)(z)\,\db\varphi(z)\dd A(z)
  &= \int_{\D} f(\zeta)\left(-\frac{1}{\pi}\int_{\D}\frac{\db\bigl(\mathcal{K}(z, \zeta)\varphi(z)\bigr)}{z - \zeta}\dd A(z)\right)\dd A(\zeta) \\
  &= \int_{\D} f(\zeta)\varphi(\zeta)\dd A(\zeta),
\end{align*}
since $\mathcal{K}(\zeta, \zeta) = 1$. Hence $\db(\op f) = f$ in the sense of distributions. The same argument with $e^{2\lambda\bar\zeta(z - \zeta)}$ in place of $\mathcal{K}(z, \zeta)$ yields $\op^0 f \in C(\Db, \C^2)$ and that $\db(\op^0 f) = f$ holds, again weakly.

(b) Calculating directly, we find the three identities
\begin{gather*}
  2\Re\bigl(\bar\zeta(z - \zeta)\bigr) - (1 - \abs{\zeta}^2) + (1 - \abs{z}^2) = -\abs{z - \zeta}^2, \\
  \abs{1 + N(1 - z\bar\zeta)}^2
    = \bigl(1 + N(1 - \abs{z}^2)\bigr)\bigl(1 + N(1 - \abs{\zeta}^2)\bigr) + N(N + 1)\abs{z - \zeta}^2, \\
  2\Re\bigl(1 + N(1 - z\bar\zeta)\bigr)
    = \bigl(1 + N(1 - \abs{z}^2)\bigr) + \bigl(1 + N(1 - \abs{\zeta}^2)\bigr) + N\abs{z - \zeta}^2.
\end{gather*}
From the first two, $\abs{e^{2\lambda\bar\zeta(z - \zeta)}} E(\zeta)/E(z) = e^{-\lambda\abs{z - \zeta}^2}$, and
\[
  \abs{\mathcal{K}(z, \zeta)}\frac{W(\zeta)}{W(z)}
  = e^{-\lambda\abs{z - \zeta}^2}
    \left(\frac{\bigl(1 + N(1 - \abs{z}^2)\bigr)\bigl(1 + N(1 - \abs{\zeta}^2)\bigr)}{\abs{1 + N(1 - z\bar\zeta)}^2}\right)^2
  \le e^{-\lambda\abs{z - \zeta}^2}.
\]
Integrating in polar coordinates about $z$ gives
\[
  \frac{1}{\pi}\int_{\D}\frac{e^{-\lambda\abs{z - \zeta}^2}}{\abs{z - \zeta}}\dd A(\zeta)
  \le 2\int_0^\infty e^{-\lambda s^2}\dd s = \sqrt{\frac{\pi}{\lambda}} \le \frac{2}{\sqrt{\lambda}},
\]
proving the bound for $\op^0$ and the first term of \eqref{eq:vaegtede_rum}.

For the second term, the second and third identities above imply
\[
  1 + N(1 - \abs{z}^2) \le 2\abs{1 + N(1 - z\bar\zeta)}, \qquad
  \abs{1 + N(1 - z\bar\zeta)} \ge N\abs{z - \zeta},
\]
while $1 + N(1 - \abs{\zeta}^2) \ge 1$ and $W(\zeta) \le \bigl(1 + N(1 - \abs{\zeta}^2)\bigr)^{-2}$. Hence
\begin{align*}
  \abs{\mathcal{K}(z, \zeta)}\frac{W(\zeta)^3}{W(z)}
  &\le \left(\frac{\bigl(1 + N(1 - \abs{z}^2)\bigr)\bigl(1 + N(1 - \abs{\zeta}^2)\bigr)}{\abs{1 + N(1 - z\bar\zeta)}^2}\right)^2
       \frac{1}{\bigl(1 + N(1 - \abs{\zeta}^2)\bigr)^4} \\
  &\le \min\left\{1,\, \frac{4}{\abs{1 + N(1 - z\bar\zeta)}^2\bigl(1 + N(1 - \abs{\zeta}^2)\bigr)^2}\right\} \\
  &\le \min\left\{1,\, \frac{4}{N^2\abs{z - \zeta}^2}\right\}.
\end{align*}
Dividing by $\pi\abs{z - \zeta}$, integrating over $\C$ in polar coordinates, and splitting at $s = 2/N$ yields
\[
  2\int_0^\infty \min\left\{1,\, \frac{4}{N^2 s^2}\right\}\dd s
  = 2\left(\frac{2}{N} + \frac{2}{N}\right) = \frac{8}{N},
\]
establishing \eqref{eq:vaegtede_rum}.

(c) For $s \in [0, 1]$, we have $e^{-\lambda(1 - s^2)} \le 1$ and $1 - s^2 \ge 1 - s$, so
\[
  W(s) \le \frac{1}{\bigl(1 + N(1 - s^2)\bigr)^2} \le \frac{1}{\bigl(1 + N(1 - s)\bigr)^2}.
\]
Since $W$ is also nondecreasing on $[0, 1]$, it follows that
\[
  \int_0^r W(s)\dd s \le r W(r) \le W(r), \qquad
  \int_0^r W(s)\dd s \le \int_0^1 \frac{ds}{\bigl(1 + N(1 - s)\bigr)^2} = \frac{1}{N + 1} < \frac{1}{N},
\]
and $\int_0^r W(s)^2\dd s \le W(r)\int_0^r W(s)\dd s \le W(r)/N$.
\end{proof}

\section{Perturbative Solutions and Removal of Zeros}\label{sec:perturb}

In this section, we describe and prove the main perturbative steps in the construction, along with the ideas for obtaining zero-free solutions, as needed for the geometric setup described in Section~\ref{sec:setup}.

Note that the weight parameter $\lambda \ge 1$ from Section~\ref{sec:inverse} is chosen separately within Lemma~\ref{lem:zeros} and within Proposition~\ref{prop:step}, and may take different values in each application.

\begin{lemma}\label{lem:zeros}
Let $u$ be a solution of \eqref{eq:dbar_eq} on $\Db$ with $t_u \ge 5/8$ on $\Db$. For every $R \in (0, 1)$ and $\eta > 0$, there exists a solution $v$ of \eqref{eq:dbar_eq} on $\Db$ such that $\norm{v - u}_\infty < \eta$ and $v(z) \ne 0$ for all $z \in \overline{D}_R$.
\end{lemma}

\begin{proof}
Set $B = 1 + \norm{u}_\infty \ge 1$ and
\[
  \eps_0 = \min\Bigl\{\frac{1}{2},\, \frac{\eta}{2},\, \frac{1}{16\sqrt{2}\,B}\Bigr\}.
\]
Whenever $v \in C(\Db, \C^2)$ satisfies $\norm{v - u}_\infty \le \eps_0$, we have $\norm{v}_\infty \le B$ and \eqref{eq:tdiff} gives $\norm{t_v - t_u}_\infty \le 2\sqrt{2}\,B\eps_0 \le 1/8$, so $t_v \ge 5/8 - 1/8 = 1/2$ on $\Db$.

Fix $\lambda \ge 1$ large enough that $10 k B^4 / \sqrt{\lambda} \le 1/5$, and consider the closed ball
\[
  \B_E = \bigl\{v \in C(\Db, \C^2) : \norm{v - u}_E \le \eps_0\bigr\}
\]
in the Banach space $(C(\Db, \C^2), \norm{\cdot}_E)$. Since $E \le 1$, every $v \in \B_E$ satisfies $\norm{v - u}_\infty \le \eps_0 < \eta$, $\norm{v}_\infty \le B$, and $t_v \ge 1/2$ on $\Db$. For $v, w \in \B_E$, monotonicity of $s \mapsto E(s)$ on $[0, 1]$ and \eqref{eq:tdiff} give
\[
  \abs{t_v(z) - t_w(z)} \le 2\sqrt{2}\,B\norm{v - w}_E\int_0^{\abs{z}} E(s)\dd s \le 2\sqrt{2}\,B E(z)\norm{v - w}_E,
\]
so \eqref{eq:Qdiff} (together with $B \ge 1$) yields
\[
  \norm{Q_k(v) - Q_k(w)}_E \le (2 + 2\sqrt{2}) k B^4\norm{v - w}_E \le 5 k B^4\norm{v - w}_E.
\]

For any holomorphic $h \in C(\Db, \C^2)$ with $\norm{h}_E \le \eps_0/2$, define
\[
  \mathcal{S}_h(v) = u + h + \op^0\bigl(Q_k(v) - Q_k(u)\bigr) \qquad (v \in \B_E).
\]
By Lemma~\ref{lem:inverse}(a)--(b),
\[
  \norm{\mathcal{S}_h(v) - \mathcal{S}_h(w)}_E \le \tfrac{10k B^4}{\sqrt{\lambda}}\norm{v - w}_E \le \tfrac{1}{5}\norm{v - w}_E,
\]
and $\norm{\mathcal{S}_h(v) - u}_E \le \norm{h}_E + \frac{1}{5}\norm{v - u}_E \le \frac{7}{10}\eps_0 < \eps_0$. By the Banach fixed-point theorem, $\mathcal{S}_h$ has a unique fixed point $v = v(h) \in \B_E$. Applying $\db$ to $v = \mathcal{S}_h(v)$ and using Lemma~\ref{lem:inverse}(a), we find $\db v = \db u + \db h + Q_k(v) - Q_k(u) = Q_k(v)$ as distributions, so $v$ is a solution on $\Db$.

For two such holomorphic maps $h, h'$ with respective fixed points $v = v(h)$ and $v' = v(h')$, the identity $v - v' - (h - h') = \op^0(Q_k(v) - Q_k(v'))$ gives $\norm{v - v' - (h - h')}_E \le \frac{1}{5}\norm{v - v'}_E$, and hence
\begin{equation}\label{eq:stab}
  \norm{v - v'}_E \le \tfrac{5}{4}\norm{h - h'}_E, \qquad
  \norm{v - v' - (h - h')}_E \le \tfrac{1}{4}\norm{h - h'}_E.
\end{equation}

By compactness, there are $\zeta_1, \dots, \zeta_J \in \overline{D}_R$ such that the compact sets
\[
  K_j = \bigl\{z \in \overline{D}_R : e^{-\lambda\abs{z - \zeta_j}^2} \ge \tfrac{1}{2}\bigr\}
  \qquad (1 \le j \le J)
\]
cover $\overline{D}_R$. The holomorphic functions $f_j(z) = E(\zeta_j) e^{2\lambda\bar\zeta_j(z - \zeta_j)}$ satisfy (by the first identity in the proof of Lemma~\ref{lem:inverse}(b))
\[
  \abs{f_j(z)} = E(z) e^{-\lambda\abs{z - \zeta_j}^2}, \qquad \norm{f_j}_E = 1.
\]

We remove the zeros on $K_1, \dots, K_J$ one set at a time. More precisely, we choose successively $p_1, \dots, p_J \in \C^2$ with $\abs{p_j} \le \eps_0/(2J)$ such that, for each $j$, the solution $v(h_j)$ given by
\[
  h_j = f_1 p_1 + \dots + f_j p_j \qquad (\norm{h_j}_E \le \eps_0/2)
\]
has no zeros on $K_1 \cup \dots \cup K_j$. Then $v = v(h_J)$ is the required solution.

Let $1 \le j \le J$, and suppose that $p_1, \dots, p_{j-1}$ have been chosen (with $h_0 = 0$ if $j = 1$). For $0 < s \le \eps_0/(2J)$, put $\Pi_s = \{p \in \C^2 : \abs{p} \le s\}$ and $v_p = v(h_{j-1} + f_j p) \in \B_E$ for $p \in \Pi_s$. By \eqref{eq:stab}, $\norm{v_p - v_0}_\infty \le \norm{v_p - v_0}_E \le \frac{5}{4}\abs{p}$, and $v_0 = v(h_{j-1})$ has no zeros on the compact set $K_1 \cup \dots \cup K_{j-1}$. We may therefore fix $s$ so small that, for every $p \in \Pi_s$, $v_p$ has no zeros on $K_1 \cup \dots \cup K_{j-1}$ either. It remains to find $p_j \in \Pi_s$ such that $v_{p_j}$ has no zeros on $K_j$.

For $z \in K_j$ and $p, p' \in \Pi_s$, we have $\norm{f_j(p - p')}_E = \abs{p - p'}$ and $\abs{f_j(z)(p - p')} \ge \frac{1}{2} E(z)\abs{p - p'}$. The reverse triangle inequality and \eqref{eq:stab} yield
\begin{equation}\label{eq:sep}
  \abs{v_p(z) - v_{p'}(z)} \ge E(z)\left(\frac{1}{2} - \frac{1}{4}\right)\abs{p - p'} \ge \frac{1}{4} e^{-\lambda}\abs{p - p'}.
\end{equation}
Moreover, for every $p \in \Pi_s$, we have $\norm{v_p}_\infty \le B$ and $\norm{Q_k(v_p)}_\infty \le \frac{k}{2} B^3$ by \eqref{eq:Gdiff} and $t_{v_p} \ge 1/2$. Lemma~\ref{lem:interior_Holder}(a) with $r = (1 + R)/2$ therefore provides $C_R > 0$, independent of $p \in \Pi_s$, such that
\begin{equation}\label{eq:vpholder}
  \abs{v_p(z) - v_p(z')} \le C_R\abs{z - z'}^{3/4} \qquad (z, z' \in \overline{D}_R,\; p \in \Pi_s).
\end{equation}

Let $S$ be the set of all $z \in K_j$ such that $v_p(z) = 0$ for some $p \in \Pi_s$. By \eqref{eq:sep}, this $p$ is uniquely determined by $z$, and we denote it by $\Theta(z)$. For $z, z' \in S$, \eqref{eq:sep} and \eqref{eq:vpholder} give
\[
  \frac{1}{4} e^{-\lambda}\abs{\Theta(z) - \Theta(z')}
  \le \abs{v_{\Theta(z')}(z)}
  = \abs{v_{\Theta(z')}(z) - v_{\Theta(z')}(z')}
  \le C_R\abs{z - z'}^{3/4}.
\]
Thus $\Theta : S \to \C^2 \cong \R^4$ is H\"older continuous with exponent $3/4$, so $\Theta(S)$ has Hausdorff dimension at most $2/(3/4) = 8/3 < 4$, and in particular Lebesgue measure zero. (Directly: for $\rho \in (0, 1)$, cover $\overline{D}_R$ by $O(\rho^{-2})$ sets of diameter at most $\rho$. Then $\Theta(S)$ is covered by $O(\rho^{-2})$ balls of radius $4 e^\lambda C_R\rho^{3/4}$, whose total volume is $O(\rho)$.) We may therefore choose $p_j \in \Pi_s \setminus \Theta(S)$. If $v_{p_j}(z) = 0$ for some $z \in K_j$, then $z \in S$ and $p_j = \Theta(z)$, a contradiction. Hence $v_{p_j}$ has no zeros on $K_j$.
\end{proof}

\begin{lemma}\label{lem:dir}
For every $\beta \in C^1(\Sph^1, \R^3)$ (identified with a $2\pi$-periodic $C^1$ curve $\theta \mapsto \beta(\theta)$) and $\delta > 0$, there exists $\boldsymbol{\sigma} \in C^1(\Sph^1, \C^2)$ with $\abs{\boldsymbol{\sigma}} \equiv 1$ such that
\begin{equation}\label{eq:dir}
  \abs{\Re\bigl(e^{i\psi} F(\boldsymbol{\sigma}(\theta))\bigr)} = 1, \qquad
  \abs{\bigl\langle\beta(\theta),\, \Re\bigl(e^{i\psi} F(\boldsymbol{\sigma}(\theta))\bigr)\bigr\rangle_{\R}} < \delta
  \qquad (\theta, \psi \in \R).
\end{equation}
\end{lemma}

\begin{proof}
Let $\pi_{12} : \R^3 \to \R^2$ be projection onto the first two coordinates. Since $\beta$ is $C^1$, the image $-\pi_{12}(\beta(\Sph^1)) \subset \R^2$ has zero planar Lebesgue measure. We may therefore choose $(\chi_1, \chi_2) \in \R^2 \setminus (-\pi_{12}(\beta(\Sph^1)))$ with $\chi_1^2 + \chi_2^2 < \delta^2$, and set $\chi = (\chi_1, \chi_2, 0)$.

The first two entries of $\beta + \chi$ never vanish simultaneously, so $\beta + \chi \ne 0$ everywhere and $\boldsymbol{\gamma} = (\beta + \chi)/\abs{\beta + \chi} = (\gamma_1, \gamma_2, \gamma_3) \in C^1(\Sph^1, \Sph^2)$ satisfies $\gamma_3^2 = 1 - \gamma_1^2 - \gamma_2^2 < 1$, hence $\gamma_3 < 1$ everywhere. Define $\boldsymbol{\sigma} = (\sigma_1, \sigma_2) \in C^1(\Sph^1, \C^2)$ by
\[
  \sigma_1 = \sqrt{\frac{1 - \gamma_3}{2}} > 0, \qquad \sigma_2 = \frac{\gamma_1 + i\gamma_2}{2\sigma_1}.
\]
Then $\abs{\sigma_2}^2 = (1 + \gamma_3)/2$, $\abs{\boldsymbol{\sigma}}^2 = 1$, and $M(\boldsymbol{\sigma}) = \boldsymbol{\gamma}$. By Lemma~\ref{lem:poly}(a), $\abs{\Re(e^{i\psi} F(\boldsymbol{\sigma}))} = 1$ and $\langle\boldsymbol{\gamma}, \Re(e^{i\psi} F(\boldsymbol{\sigma}))\rangle_{\R} = 0$ for all $\psi \in \R$. Hence $\langle\beta + \chi, \Re(e^{i\psi} F(\boldsymbol{\sigma}))\rangle_{\R} = 0$, and therefore
\[
  \abs{\bigl\langle\beta,\, \Re\bigl(e^{i\psi} F(\boldsymbol{\sigma})\bigr)\bigr\rangle_{\R}}
  = \abs{\bigl\langle\chi,\, \Re\bigl(e^{i\psi} F(\boldsymbol{\sigma})\bigr)\bigr\rangle_{\R}}
  \le \abs{\chi} < \delta. \qedhere
\]
\end{proof}

We next replace the direction field $\boldsymbol{\sigma}$ by a polynomial that oscillates at frequency about $N$ and is concentrated where $1 - \abs{z} = O(1/N)$. For a fixed direction $v_0 \in \C^2$, functions of the form $\sqrt{2N + 1}\,z^N q_0(z) v_0$ with a Laurent polynomial $q_0$ (avoiding simultaneous zeros by general position) appear in \cite[Lemma~3.1]{AF15}.

\begin{lemma}\label{lem:wave}
Let $\boldsymbol{\sigma} \in C(\Sph^1, \C^2)$ with $\abs{\boldsymbol{\sigma}} \equiv 1$, and let $\delta \in (0, 1/16]$. There exist an integer $m \ge 0$ and a constant $C_\sigma \ge 1 + m$, depending only on $\boldsymbol{\sigma}$ and $\delta$, such that for every integer $N \ge 6 C_\sigma/\delta$ there is a $\C^2$-valued polynomial $P_N$ in $z$ with the following properties for all $z = r e^{i\theta} \in \Db$.
\begin{enumerate}
\item[(a)] $\abs{P_N(z)} \le (1 + \delta/6)\,r^{N - m}$.
\item[(b)] If $r \ge 1 - \tfrac{1}{N}$, then $\abs{P_N(z)} \ge (1 - \delta/3)\,r^N$.
\item[(c)] $\displaystyle\left\lvert X_{P_N}(r e^{i\theta}) - \frac{r^{2N+1}}{2N+1}\Re\bigl(e^{i(2N+1)\theta}F(\boldsymbol{\sigma}(\theta))\bigr)\right\rvert \le \frac{\delta}{N}$.
\end{enumerate}
\end{lemma}

\begin{proof}
By the density of trigonometric polynomials in $C(\Sph^1)$ (Stone--Weierstrass theorem), there exist an integer $m \ge 0$ and coefficients $c_j \in \C^2$ ($\abs{j} \le m$) such that
\[
  \left\lvert\sum_{\abs{j} \le m} c_j e^{ij\theta} - \boldsymbol{\sigma}(\theta)\right\rvert \le \frac{\delta}{6}
  \qquad (\theta \in \R).
\]
Define the polynomial $q(z) = \sum_{\abs{j} \le m} c_j z^{j + m}$ and set
\[
  C_\sigma = 1 + m + \sup_{\Db}\abs{q'}, \qquad P_N(z) = z^{N - m} q(z).
\]
If $N \ge 6 C_\sigma/\delta$, then $N \ge 96(1 + m) > 2m$, so $P_N$ is a polynomial and $2(N - m) \ge N$.

On $\partial\D$, we have $\abs{q(e^{i\theta}) - e^{im\theta}\boldsymbol{\sigma}(\theta)} \le \delta/6$, so $1 - \delta/6 \le \abs{q} \le 1 + \delta/6$. The upper bound extends to $\Db$ by the maximum principle, applied to $\langle q, \boldsymbol{e}\rangle_{\C}$ for each unit vector $\boldsymbol{e} \in \C^2$, and (a) follows. If $r \ge 1 - \tfrac{1}{N}$, then
\[
  \abs{q(r e^{i\theta})} \ge \abs{q(e^{i\theta})} - C_\sigma(1 - r) \ge 1 - \frac{\delta}{6} - \frac{C_\sigma}{N} \ge 1 - \frac{\delta}{3},
\]
and (b) follows from $r^{N - m} \ge r^N$.

For (c), let $0 \le s \le 1$. Since $1 - s^m \le m(1 - s)$,
\[
  \abs{q(s e^{i\theta}) - s^m e^{im\theta}\boldsymbol{\sigma}(\theta)}
  \le \abs{q(s e^{i\theta}) - q(e^{i\theta})} + \frac{\delta}{6} + (1 - s^m)
  \le \frac{\delta}{6} + C_\sigma(1 - s).
\]
Using $F(\zeta\xi) = \zeta^2 F(\xi)$ for $\zeta \in \C$, \eqref{eq:Fdiff}, and $\sqrt{2}\,(2 + \delta/6) \le 3$, we obtain
\begin{align*}
  \abs{F\bigl(P_N(s e^{i\theta})\bigr) - s^{2N}e^{2iN\theta}F(\boldsymbol{\sigma}(\theta))}
  &= s^{2(N - m)}\abs{F\bigl(q(s e^{i\theta})\bigr) - F\bigl(s^m e^{im\theta}\boldsymbol{\sigma}(\theta)\bigr)} \\
  &\le 3 s^N\Bigl(\frac{\delta}{6} + C_\sigma(1 - s)\Bigr).
\end{align*}
By \eqref{eq:radial}, the difference in (c) is the real part of $e^{i\theta}$ times the integral over $[0, r]$ of the difference on the left-hand side. Since $\int_0^1 s^N\dd s < 1/N$ and $\int_0^1 s^N(1 - s)\dd s < 1/N^2$, its norm is at most $3\bigl(\frac{\delta}{6N} + \frac{C_\sigma}{N^2}\bigr) \le \frac{\delta}{N}$.
\end{proof}

\begin{proposition}\label{prop:step}
For each integer $k \ge 1$, there exist constants $\delta_* \in (0, 1)$ and $C_* > 0$, depending only on $k$, with the following property. Let $u$ be a solution of \eqref{eq:dbar_eq} on $\Db$ with $\sup_{\Db}\abs{X_u} \le 1/4$. For every $\delta \in (0, \delta_*]$, $r_* \in (0, 1)$, and $\eta > 0$, and every sufficiently large integer $N$ (depending on $u$, $\delta$, $r_*$, and $\eta$), there exists a solution $u^+$ of \eqref{eq:dbar_eq} on $\Db$ such that, writing
\[
  A = \sqrt{\delta N}, \qquad
  \A_N = \Bigl\{z \in \D : 1 - \frac{1}{N} \le \abs{z} \le 1 - \tfrac{1}{2N}\Bigr\},
\]
one has
\begin{enumerate}
\item[(i)] $1 - \tfrac{1}{N} > r_*$ and $\sup_{\overline{D}_{r_*}}\abs{u^+ - u} < \eta$,
\item[(ii)] $\abs{X_{u^+}(z)}^2 \le \abs{X_u(z)}^2 + C_*\delta^2$ for all $z \in \Db$,
\item[(iii)] $\abs{u^+(z)} \ge A/16$ on $\A_N$, and $u^+(z) \ne 0$ on $\overline{D}_{1 - \tfrac{1}{2N}}$.
\end{enumerate}
\end{proposition}

\begin{proof}
Set $C_1 = 32$. Then
\[
  (1 + s)^2 e^{-s/4} \le C_1 \qquad (s \ge 0),
\]
since $32 e^{s/4} \ge 32\bigl(1 + \frac{s}{4} + \frac{s^2}{32}\bigr) = 32 + 8s + s^2 \ge (1 + s)^2$. Define four further numerical constants recursively by
\begin{align*}
  C_2 &= 2\sqrt{2}\,(1 + 2 C_1), &
  C_3 &= 16 C_1^2 + 32 C_1^3 C_2, \\
  C_4 &= 32 C_1 C_3, &
  C_5 &= 1 + 4\sqrt{2}\,C_1(1 + C_4).
\end{align*}
We assume $\delta \in (0, 1/16]$ and impose three further smallness conditions on $\delta$, in terms of $C_1, \dots, C_5$ and $k$, as they arise. At the end of the proof, we choose $\delta_*$ such that all of them hold for $\delta \le \delta_*$, and we set $C_* = 3 + C_5 k$.

Let $u$ be as stated, and put $B = 1 + \norm{u}_\infty \ge 1$. Then $t_u = 1 + (X_u)_3 \ge 3/4$ on $\Db$, and the boundary curve $\theta \mapsto X_u(e^{i\theta})$ lies in $C^1(\Sph^1, \R^3)$ by Proposition~\ref{prop:geom}. Let $\boldsymbol{\sigma} \in C^1(\Sph^1, \C^2)$ be given by Lemma~\ref{lem:dir} for this boundary curve and $\delta$, and let $m$, $C_\sigma$, and $P_N$ be as in Lemma~\ref{lem:wave} for $\boldsymbol{\sigma}$ and $\delta$.

Choose $\lambda \ge 1$ such that $B^4/\sqrt{\lambda} \le \delta$. Since $A = \sqrt{\delta N} \to \infty$ while $A/N = \sqrt{\delta/N} \to 0$ as $N \to \infty$, we may take any integer $N$ large enough that
\begin{equation}\label{eq:N_betingelser}
\begin{gathered}
  N \ge \max\{6 C_\sigma/\delta,\, 4\lambda + 2m\}, \qquad
  A \ge 32B, \qquad
  \frac{BA}{N} \le \delta^2, \\
  1 - \frac{1}{N} > r_*, \qquad
  \frac{2 C_1 A}{\bigl(1 + N(1 - r_*^2)\bigr)^2} < \frac{\eta}{2}.
\end{gathered}
\end{equation}
Then $A^2/N = \delta$, $B^2/N \le BA/(32N) < \delta$, and $A/N \le BA/N \le \delta^2 < 1 \le B < A$.

\smallskip
\noindent\emph{Step 1: Solving for the nonlinear correction.}
Set $\Psi = A P_N$. This is a polynomial in $z$, so $\db\Psi = 0$. Since $\abs{z}^2 = 1 - (1 - \abs{z}^2) \le e^{-(1 - \abs{z}^2)}$ and $N \ge 4\lambda + 2m$,
\[
  \abs{z}^{N - m}
  \le e^{-\frac{N - m}{2}(1 - \abs{z}^2)}
  \le e^{-\frac{N}{4}(1 - \abs{z}^2)} e^{-\lambda(1 - \abs{z}^2)}
  \le C_1 W(z).
\]
By Lemma~\ref{lem:wave}(a) and $\delta \le 1/16$,
\[
  \abs{\Psi} \le \Bigl(1 + \frac{\delta}{6}\Bigr) C_1 A W < \frac{3}{2} C_1 A W.
\]

Work in the closed ball
\[
  \B_W = \bigl\{w \in C(\Db, \C^2) : \norm{w}_W \le \tfrac{1}{16} A\bigr\}
\]
in the Banach space $(C(\Db, \C^2), \norm{\cdot}_W)$. For every $w \in \B_W$, the map $u + \Psi + w$ satisfies
\[
  \norm{(u + \Psi + w) - u}_W \le \frac{3}{2} C_1 A + \frac{1}{16} A \le 2 C_1 A,
\]
since $C_1 \ge 1$.

Consider any two maps $v_1, v_2 \in C(\Db, \C^2)$ with $\norm{v_1 - u}_W \le 2 C_1 A$ and $\norm{v_2 - u}_W \le 2 C_1 A$, so that $\abs{v_1}, \abs{v_2} \le B + 2 C_1 A W$. By \eqref{eq:tdiff} and \eqref{eq:radw},
\begin{align*}
  \abs{t_{v_1}(z) - t_{v_2}(z)}
  &\le 2\sqrt{2}\,\norm{v_1 - v_2}_W \int_0^{\abs{z}} \bigl(B W(s) + 2 C_1 A W(s)^2\bigr)\dd s \\
  &\le 2\sqrt{2}\,\norm{v_1 - v_2}_W \min\Bigl\{\Bigl(B + \frac{2 C_1 A}{N}\Bigr) W(z),\; \frac{B + 2 C_1 A}{N}\Bigr\} \\
  &\le C_2\norm{v_1 - v_2}_W \min\Bigl\{B W(z),\; \frac{A}{N}\Bigr\},
\end{align*}
since $A/N \le B < A$. Taking $v_2 = u$ and using $\norm{v_1 - u}_W \le 2 C_1 A$ yields $\norm{t_{v_1} - t_u}_\infty \le 2 C_1 C_2 A^2/N = 2 C_1 C_2\delta$. Under the first smallness condition $2 C_1 C_2\delta \le 1/8$, we have $t_{v_1} \ge 3/4 - 1/8 = 5/8 > 1/2$ on $\Db$.

By $(x + y)^2 \le 2(x^2 + y^2)$ and $(x + y)^3 \le 4(x^3 + y^3)$ for $x, y \ge 0$ (together with $C_1 \ge 1$), we have
\[
  \abs{v_1}^2 + \abs{v_2}^2 \le 16 C_1^2\bigl(B^2 + A^2 W^2\bigr), \qquad
  \abs{v_2}^3 \le 32 C_1^3\bigl(B^3 + A^3 W^3\bigr).
\]
We now apply \eqref{eq:Qdiff}. In the product $\abs{v_2}^3\abs{t_{v_1} - t_{v_2}}$, we bound the minimum above by $B W$ in the term with $B^3$, and by $A/N$ in the term with $A^3 W^3$. This gives
\begin{align*}
  \abs{Q_k(v_1) - Q_k(v_2)}
  &\le k\norm{v_1 - v_2}_W\Bigl(16 C_1^2\bigl(B^2 W + A^2 W^3\bigr) + 32 C_1^3 C_2\Bigl(B^4 W + \frac{A^4}{N} W^3\Bigr)\Bigr) \\
  &\le C_3 k\norm{v_1 - v_2}_W\bigl(B^4 W + A^2 W^3\bigr),
\end{align*}
since $B \ge 1$ and $A^4/N = \delta A^2 \le A^2$. Lemma~\ref{lem:inverse}(b) and $B^4/\sqrt{\lambda} \le \delta$ therefore give
\begin{equation}\label{eq:lipop}
  \norm{\op\bigl(Q_k(v_1) - Q_k(v_2)\bigr)}_W
  \le 8 C_3 k\Bigl(\frac{B^4}{\sqrt{\lambda}} + \frac{A^2}{N}\Bigr)\norm{v_1 - v_2}_W
  \le 16 C_3 k\delta\norm{v_1 - v_2}_W.
\end{equation}

Define $\mathcal{S}_W(w) = \op\bigl(Q_k(u + \Psi + w) - Q_k(u)\bigr)$ for $w \in \B_W$. Imposing the second smallness condition $C_4 k\delta \le 1/16$ (which implies $16 C_3 k\delta = \frac{1}{2C_1} C_4 k\delta < 1/2$), we deduce from \eqref{eq:lipop} that for all $w, w' \in \B_W$,
\[
  \norm{\mathcal{S}_W(w) - \mathcal{S}_W(w')}_W \le \frac{1}{2}\norm{w - w'}_W,
\]
and, since $\norm{(u + \Psi + w) - u}_W \le 2 C_1 A$,
\[
  \norm{\mathcal{S}_W(w)}_W \le (16 C_3 k\delta)(2 C_1 A) = C_4 k\delta A \le \frac{A}{16}.
\]
Hence $\mathcal{S}_W(\B_W) \subset \B_W$, and the Banach fixed-point theorem yields a unique fixed point $w \in \B_W$. Set
\[
  v = u + \Psi + w.
\]
Since $\db u = Q_k(u)$ and $\db\Psi = 0$, Lemma~\ref{lem:inverse}(a) gives
\[
  \db v = Q_k(u) + \bigl(Q_k(v) - Q_k(u)\bigr) = Q_k(v) \qquad \text{weakly on } \D,
\]
and $t_v \ge 5/8$ on $\Db$ by the above. Hence $v$ is a solution of \eqref{eq:dbar_eq} on $\Db$. Moreover,
\begin{equation}\label{eq:ebound}
  \norm{w}_W = \norm{\mathcal{S}_W(w)}_W \le C_4 k\delta A.
\end{equation}

\smallskip
\noindent\emph{Step 2: Controlling $\abs{X_v}^2$.}
Define
\[
  Y(r e^{i\theta}) = \frac{A^2 r^{2N + 1}}{2N + 1}\Re\bigl(e^{i(2N + 1)\theta} F(\boldsymbol{\sigma}(\theta))\bigr),
  \qquad
  Z = X_v - X_u - Y.
\]
By \eqref{eq:dir} and $A^2 = \delta N$,
\[
  \abs{Y(r e^{i\theta})} = \frac{A^2 r^{2N + 1}}{2N + 1} \le \frac{\delta}{2} r^{2N + 1}.
\]
Since $F(A\xi) = A^2 F(\xi)$, we have $X_\Psi = A^2 X_{P_N}$, and Lemma~\ref{lem:wave}(c) gives
\begin{equation}\label{eq:XPsi}
  \norm{X_\Psi - Y}_\infty \le \frac{A^2\delta}{N} = \delta^2.
\end{equation}
By \eqref{eq:radialspeed} and \eqref{eq:dir}, $\abs{X_u(r e^{i\theta}) - X_u(e^{i\theta})} \le B^2(1 - r)$ and $\abs{\langle X_u(e^{i\theta}), Y(r e^{i\theta})\rangle_{\R}} \le \frac{1}{2}\delta^2 r^{2N+1}$. Since $(2N + 1)\,r^{2N+1}(1 - r) \le (1 - r)\sum_{\ell=0}^{2N} r^\ell = 1 - r^{2N+1} \le 1$, we have $r^{2N+1}(1 - r) < (2N)^{-1}$. As $B^2/N < \delta$, writing $X_u(r e^{i\theta}) = X_u(e^{i\theta}) + \bigl(X_u(r e^{i\theta}) - X_u(e^{i\theta})\bigr)$ gives
\[
  \abs{\langle X_u(r e^{i\theta}), Y(r e^{i\theta})\rangle_{\R}}
  \le \frac{\delta}{2} r^{2N + 1}\bigl(\delta + B^2(1 - r)\bigr)
  \le \frac{\delta}{2}\Bigl(\delta + \frac{B^2}{2N}\Bigr)
  \le \frac{3}{4}\delta^2.
\]

Writing
\[
  F(u + \Psi + w) - F(u) - F(\Psi)
  = \bigl(F(u + \Psi + w) - F(u) - F(\Psi + w)\bigr) + \bigl(F(\Psi + w) - F(\Psi)\bigr),
\]
applying \eqref{eq:Fdiff}--\eqref{eq:Fcross}, and using $\abs{u} \le B$, $\abs{\Psi} + \abs{w} \le 2 C_1 A W$, $2\abs{\Psi} + \abs{w} \le 4 C_1 A W$, and \eqref{eq:ebound} gives
\begin{align*}
  \abs{F(u + \Psi + w) - F(u) - F(\Psi)}
  &\le \sqrt{2}\bigl(2\abs{u}(\abs{\Psi} + \abs{w}) + (2\abs{\Psi} + \abs{w})\abs{w}\bigr) \\
  &\le 4\sqrt{2}\,C_1\bigl(B A W + C_4 k\delta A^2 W^2\bigr).
\end{align*}
Integrating along each radius via \eqref{eq:radw} (with $W(r) \le 1$) and adding \eqref{eq:XPsi} yields
\[
  \norm{Z}_\infty \le \norm{X_v - X_u - X_\Psi}_\infty + \norm{X_\Psi - Y}_\infty
  \le 4\sqrt{2}\,C_1\Bigl(\frac{BA}{N} + C_4 k\delta\frac{A^2}{N}\Bigr) + \delta^2
  \le C_5 k\delta^2,
\]
using \eqref{eq:N_betingelser} and $k \ge 1$. Under the third smallness condition $C_5 k\delta \le 1/4$, we have $\norm{Z}_\infty \le \delta/4$, so $2\abs{X_u} + 2\abs{Y} + \abs{Z} \le \frac{1}{2} + \delta + \frac{1}{4}\delta < 1$, and hence
\[
  \abs{X_v}^2 - \abs{X_u}^2
  = 2\langle X_u, Y\rangle_{\R} + \abs{Y}^2 + \langle 2 X_u + 2 Y + Z,\, Z\rangle_{\R}
  \le \frac{7}{4}\delta^2 + C_5 k\delta^2
  \le (2 + C_5 k)\delta^2.
\]

\smallskip
\noindent\emph{Step 3: Annulus lower bound, interior stability, and zero removal.}
On $\A_N$ we have $\abs{z}^N \ge (1 - \tfrac{1}{N})^N \ge 1/4$, because $(1 - \tfrac{1}{N})^{N/2} \ge 1 - \tfrac{N}{2}\tfrac{1}{N} = \tfrac{1}{2}$ by Bernoulli's inequality (as $N \ge 2$). Since $\delta \le 1/16$ gives $1 - \delta/3 > 7/8$, Lemma~\ref{lem:wave}(b), \eqref{eq:N_betingelser}, and $w \in \B_W$ yield
\[
  \abs{v(z)}
  \ge \abs{\Psi(z)} - \abs{u(z)} - \abs{w(z)}
  \ge \frac{7}{32} A - \frac{1}{32} A - \frac{1}{16} A
  = \frac{A}{8}
  \qquad (z \in \A_N).
\]
On $\overline{D}_{r_*}$, $W(z) \le \bigl(1 + N(1 - r_*^2)\bigr)^{-2}$, so \eqref{eq:N_betingelser} gives
\[
  \sup_{\overline{D}_{r_*}}\abs{v - u}
  \le \frac{2 C_1 A}{\bigl(1 + N(1 - r_*^2)\bigr)^2}
  < \frac{\eta}{2}.
\]

Finally, since $t_v \ge 5/8$, we may apply Lemma~\ref{lem:zeros} to $v$ on $\overline{D}_{1 - \tfrac{1}{2N}}$ (which selects its own weight parameter $\lambda$ depending on $v$) with tolerance
\[
  \eta_0 = \min\Bigl\{\frac{\eta}{2},\; \frac{A}{16},\; \frac{\delta^2}{10 C_1 A}\Bigr\}
\]
to obtain a solution $u^+$ on $\Db$, nonvanishing on $\overline{D}_{1 - \tfrac{1}{2N}}$, with $\norm{u^+ - v}_\infty < \eta_0$. Since $\norm{v}_\infty \le B + 2 C_1 A < 3 C_1 A$ and $\norm{u^+ - v}_\infty < A/16 < C_1 A$, we have $\abs{u^+} + \abs{v} < 7 C_1 A$. Hence \eqref{eq:tdiff} and $7\sqrt{2} < 10$ give $\norm{X_{u^+} - X_v}_\infty < \delta^2$. Moreover, $\abs{X_v} \le \abs{X_u} + \abs{Y} + \abs{Z} \le \frac{1}{4} + \frac{3}{4}\delta$, so
\[
  \abs{X_{u^+}} + \abs{X_v}
  \le 2\abs{X_v} + \norm{X_{u^+} - X_v}_\infty
  \le \frac{1}{2} + \frac{3}{2}\delta + \delta^2 < 1.
\]
Therefore $\abs{X_{u^+}}^2 - \abs{X_v}^2 = \langle X_{u^+} + X_v,\, X_{u^+} - X_v\rangle_{\R} \le \delta^2$ on $\Db$. Taking
\[
  \delta_* = \min\Bigl\{\frac{1}{16},\; \frac{1}{16 C_1 C_2},\; \frac{1}{16 C_4 k},\; \frac{1}{4 C_5 k}\Bigr\},
  \qquad
  C_* = 3 + C_5 k,
\]
both depending only on $k$, yields (i)--(iii).
\end{proof}

\section{Proofs of Theorem~\ref{thm:hovedsaetningen} and Corollary~\ref{cor:sc}}

\begin{proof}[Proof of Theorem~\ref{thm:hovedsaetningen}]
Fix $n \ge 3$ and set $k = n - 2 \ge 1$. Let $\delta_*, C_*$ be the constants of Proposition~\ref{prop:step}, and put
\[
  \delta_0 = \min\bigl\{\delta_*,\, (64 C_*)^{-1/2}\bigr\}, \qquad
  \delta_j = \frac{\delta_0}{j} \quad (j \ge 1).
\]
Then $\delta_j \in (0, \delta_*]$, $\sum_{j=1}^\infty \delta_j = \infty$, and $\sum_{j=1}^\infty \delta_j^2 \le \delta_0^2\bigl(1 + \sum_{j=2}^\infty\bigl(\frac{1}{j - 1} - \frac{1}{j}\bigr)\bigr) = 2\delta_0^2$, so
\begin{equation}\label{eq:kvadrat_sum}
  \frac{1}{64} + C_*\sum_{j=1}^\infty \delta_j^2 \le \frac{1}{64} + 2 C_*\delta_0^2 \le \frac{3}{64} < \frac{1}{16}.
\end{equation}

Take the constant initial solution $u_0 = (1/4, 1/4)$ on $\Db$ and $r_0 = 1/2$. Then $G_k(u_0) = 0$, $F(u_0) = (0, i/8, 1/8)$, and
\[
  X_{u_0}(x + iy) = \Bigl(0,\; -\frac{y}{8},\; \frac{x}{8}\Bigr), \qquad
  t_{u_0}(x + iy) = 1 + \frac{x}{8} \ge \frac{7}{8} > 0, \qquad
  \sup_{\Db}\abs{X_{u_0}}^2 = \frac{1}{64}.
\]

Inductively, given a solution $u_{j-1}$ on $\Db$ and $r_{j-1} \in (0, 1)$ with $u_{j-1} \ne 0$ on $\overline{D}_{r_{j-1}}$ and $\sup_{\Db}\abs{X_{u_{j-1}}}^2 \le 1/64 + C_*\sum_{\ell=1}^{j-1}\delta_\ell^2 < 1/16$, set
\[
  \eta_j = 2^{-j-2}\min\left\{1,\, \min_{\overline{D}_{r_{j-1}}}\abs{u_{j-1}}\right\} > 0.
\]
Apply Proposition~\ref{prop:step} with $u = u_{j-1}$, $\delta = \delta_j$, $r_* = r_{j-1}$, $\eta = \eta_j$, and an admissible integer $N_j \ge 2^j$ to obtain $u_j = u^+$ and set $r_j = 1 - \tfrac{1}{2N_j}$. Then $u_j \ne 0$ on $\overline{D}_{r_j}$, $\sup_{\Db}\abs{X_{u_j}}^2 \le 1/64 + C_*\sum_{\ell=1}^j \delta_\ell^2 < 1/16$ by \eqref{eq:kvadrat_sum}, and the annuli $\A_{N_j}$ are pairwise disjoint with $r_{j-1} < 1 - \tfrac{1}{N_j} < 1 - \tfrac{1}{2N_j} = r_j \nearrow 1$.

For every $L \ge 1$ and $j > L$, we have $\overline{D}_{r_L} \subset \overline{D}_{r_{j-1}}$, so
\[
  \sup_{\overline{D}_{r_L}}\abs{u_j - u_{j-1}} < \eta_j \le 2^{-j-2}.
\]
Since $\sum_j 2^{-j-2} < \infty$ and $r_L \nearrow 1$, the $u_j$ converge locally uniformly on $\D$ to a continuous map $u: \D \to \C^2$. Because the integral \eqref{eq:radial} for $X_{u_j}(z)$ depends only on $u_j|_{\overline{D}_{\abs{z}}}$, we obtain $X_{u_j} \to X_u$ locally uniformly on $\D$. Thus $X_u(0) = 0$ and $\abs{X_u} \le 1/4$ on $\D$, giving $3/4 \le t_u = 1 + (X_u)_3 \le 5/4$.

Consequently $Q_k(u_j) \to Q_k(u)$ locally uniformly on $\D$. Testing \eqref{eq:dbar_eq} for $u_j$ against each $\varphi \in C_c^\infty(\D)$ and passing to the limit shows that $u$ solves \eqref{eq:dbar_eq} on $\D$, and Lemma~\ref{lem:interior_Holder}(b) gives $u \in C^\infty(\D, \C^2)$.

For every $j \ge 1$, $z \in \overline{D}_{r_j}$, and $\ell > j$, we have $\overline{D}_{r_j} \subset \overline{D}_{r_{\ell-1}}$, so the choice of $\eta_\ell$ yields $\abs{u_\ell(z)} \ge (1 - 2^{-\ell-2})\abs{u_{\ell-1}(z)}$. By induction, $\prod_{\ell=j+1}^L (1 - 2^{-\ell-2}) \ge 1 - \sum_{\ell=j+1}^L 2^{-\ell-2} \ge 1/2$. Letting now $L \to \infty$ then gives
\begin{equation}\label{eq:lower}
  \abs{u(z)} \ge \tfrac{1}{2}\abs{u_j(z)} \qquad (z \in \overline{D}_{r_j}).
\end{equation}
Thus $u$ vanishes nowhere on $\D$, and \eqref{eq:lower} gives $\abs{u(z)} \ge \sqrt{\delta_j N_j}/32$ on $\A_{N_j}$. Hence $\Phi_u : \D \times \Sph^k \to \R^{n+1}$ is a smooth minimal immersion by Proposition~\ref{prop:geom}. Scaling by the constant $1/2$ preserves minimality and multiplies the induced metric by $1/4$, so $\Phi = \frac{1}{2}\Phi_u$ is a smooth minimal immersion into $B_1(0) \subset \R^{n+1}$ with
\[
  \abs{\Phi(z, \omega)} = \tfrac{1}{2}\bigl((X_u)_1(z)^2 + (X_u)_2(z)^2 + t_u(z)^2\bigr)^{1/2}
  = \tfrac{1}{2}\abs{X_u(z) + (0, 0, 1)} \le \tfrac{5}{8}
\]
and induced metric
\[
  g_\Phi = \tfrac{1}{4}\bigl(\abs{u}^4\abs{dz}^2 + t_u^2 g_{\Sph^k}\bigr).
\]

To establish completeness, fix $\omega_0 \in \Sph^k$ and an integer $L \ge 1$, and let $(z_*, \omega_*) \in \D \times \Sph^k$ satisfy $\abs{z_*} > r_L$. Let $\alpha = (z, \omega) : [0, 1] \to \D \times \Sph^k$ be any piecewise $C^1$ curve from $(0, \omega_0)$ to $(z_*, \omega_*)$. For $1 \le j \le L$, set
\[
  \tau_j^+ = \inf\Bigl\{\tau \in [0, 1] : \abs{z(\tau)} = 1 - \frac{1}{2N_j}\Bigr\}, \qquad
  \tau_j^- = \sup\Bigl\{\tau \in [0, \tau_j^+] : \abs{z(\tau)} = 1 - \frac{1}{N_j}\Bigr\}.
\]
Because $0 < 1 - \frac{1}{N_1} < 1 - \frac{1}{2N_1} < \dots < 1 - \frac{1}{N_L} < 1 - \frac{1}{2N_L} < \abs{z_*}$, the intermediate value theorem ensures that these times are well-defined and strictly ordered ($\tau_1^- < \tau_1^+ < \dots < \tau_L^- < \tau_L^+$), so the intervals $[\tau_j^-, \tau_j^+]$ are pairwise disjoint and $z([\tau_j^-, \tau_j^+]) \subset \A_{N_j}$.

By the fundamental theorem of calculus on each $C^1$ piece and the triangle inequality,
\[
  \int_{\tau_j^-}^{\tau_j^+} \abs{z'(\tau)}\dd\tau
  \ge \abs{z(\tau_j^+) - z(\tau_j^-)}
  \ge \abs{z(\tau_j^+)} - \abs{z(\tau_j^-)}
  = \Bigl(1 - \frac{1}{2N_j}\Bigr) - \Bigl(1 - \frac{1}{N_j}\Bigr)
  = \frac{1}{2N_j}.
\]
Dropping the nonnegative spherical term in $g_\Phi$, the $g_\Phi$-length of $\alpha$ satisfies
\[
  \operatorname{Length}_{g_\Phi}(\alpha)
  \ge \sum_{j=1}^L \int_{\tau_j^-}^{\tau_j^+} \frac{1}{2}\abs{u(z(\tau))}^2\abs{z'(\tau)}\dd\tau
  \ge \sum_{j=1}^L \frac{\delta_j N_j}{2048}\frac{1}{2N_j}
  = \frac{1}{4096}\sum_{j=1}^L \delta_j.
\]
Taking the infimum over all such curves gives $d_{g_\Phi}\bigl((0, \omega_0), (z_*, \omega_*)\bigr) \ge \frac{1}{4096}\sum_{j=1}^L \delta_j$.

Now let $\{(z_\ell, \omega_\ell)\}_{\ell \ge 1}$ be a Cauchy sequence in $(\D \times \Sph^k, d_{g_\Phi})$. Every Cauchy sequence is bounded, so $\sup_{\ell \ge 1} d_{g_\Phi}\bigl((0, \omega_0), (z_\ell, \omega_\ell)\bigr)$ is finite. Since $\sum_{j=1}^\infty \delta_j = \infty$, we may pick an integer $L \ge 1$ such that
\[
  \frac{1}{4096}\sum_{j=1}^L \delta_j > \sup_{\ell \ge 1} d_{g_\Phi}\bigl((0, \omega_0), (z_\ell, \omega_\ell)\bigr).
\]
By the distance lower bound above, $\abs{z_\ell} \le r_L$ for every $\ell \ge 1$, so the sequence lies in the compact set $\overline{D}_{r_L} \times \Sph^k$. Hence it admits a subsequence converging to some $(z_\infty, \omega_\infty) \in \overline{D}_{r_L} \times \Sph^k$. For any $(z, \omega) \in \overline{D}_{r_L} \times \Sph^k$, joining $(z, \omega)$ to $(z_\infty, \omega)$ by the straight segment in the disk $\overline{D}_{r_L}$ at fixed $\omega$, and then to $(z_\infty, \omega_\infty)$ along a shortest great-circle arc on $\Sph^k$ at fixed $z_\infty$, yields (since $t_u \le 5/4$ on $\D$)
\[
  d_{g_\Phi}\bigl((z, \omega),\, (z_\infty, \omega_\infty)\bigr)
  \le \Bigl(\frac{1}{2}\max_{\overline{D}_{r_L}}\abs{u}^2\Bigr)\abs{z - z_\infty}
    + \frac{5}{8}\, d_{\Sph^k}(\omega, \omega_\infty),
\]
where $d_{\Sph^k}(\omega, \omega') = \arccos\langle\omega, \omega'\rangle_{\R}$ denotes the round geodesic distance on $\Sph^k$. Thus this subsequence also converges to $(z_\infty, \omega_\infty)$ in $d_{g_\Phi}$. Because a Cauchy sequence with a convergent subsequence converges to the same limit, $\{(z_\ell, \omega_\ell)\}_{\ell \ge 1}$ converges to $(z_\infty, \omega_\infty)$ in $(\D \times \Sph^k, d_{g_\Phi})$, so $(\D \times \Sph^k, g_\Phi)$ is complete.
\end{proof}

\begin{proof}[Proof of Corollary~\ref{cor:sc}]
For $n \ge 4$, $\Sph^{n-2}$ is simply connected, so Theorem~\ref{thm:hovedsaetningen} suffices. For $n = 3$, lift $\Phi$ to the universal cover $\Phi_{\R} : \D \times \R \to B_1(0) \subset \R^4$,
\[
  \Phi_{\R}(z, \theta) = \tfrac{1}{2}\bigl((X_u)_1(z),\, (X_u)_2(z),\, t_u(z)\cos\theta,\, t_u(z)\sin\theta\bigr).
\]
Minimality is local, and the induced metric is $g_{\Phi_{\R}} = \frac{1}{4}(\abs{u}^4\abs{dz}^2 + t_u^2\,d\theta^2)$. Since $t_u \ge 3/4$, any piecewise $C^1$ curve $\alpha = (z, \theta) : [0, 1] \to \D \times \R$ from $(0, 0)$ to $(z_*, \theta_*)$ satisfies
\[
  \operatorname{Length}_{g_{\Phi_{\R}}}(\alpha)
  \ge \int_0^1 \frac{1}{2} t_u(z(\tau))\abs{\theta'(\tau)}\dd\tau
  \ge \frac{3}{8}\abs{\theta_*},
\]
while the annulus estimate of Theorem~\ref{thm:hovedsaetningen} bounds its length from below by $\frac{1}{4096}\sum_{j=1}^L \delta_j$ whenever $\abs{z_*} > r_L$.

Let $\{(z_\ell, \theta_\ell)\}_{\ell \ge 1}$ be a Cauchy sequence in $(\D \times \R, d_{g_{\Phi_{\R}}})$. Because the sequence is $d_{g_{\Phi_{\R}}}$-bounded,
\[
  \sup_{\ell \ge 1} d_{g_{\Phi_{\R}}}\bigl((0, 0), (z_\ell, \theta_\ell)\bigr) < \infty,
\]
so the two lower bounds confine the entire sequence to a compact cylinder $\overline{D}_{r_L} \times [-T, T]$ for some integer $L \ge 1$ and $T > 0$. Hence it admits a subsequence converging to some $(z_\infty, \theta_\infty) \in \overline{D}_{r_L} \times [-T, T]$. For any $(z, \theta) \in \overline{D}_{r_L} \times [-T, T]$, joining $(z, \theta)$ to $(z_\infty, \theta_\infty)$ by a straight segment in $\overline{D}_{r_L}$ followed by an interval in $[-T, T]$ yields
\[
  d_{g_{\Phi_{\R}}}\bigl((z, \theta),\, (z_\infty, \theta_\infty)\bigr)
  \le \Bigl(\frac{1}{2}\max_{\overline{D}_{r_L}}\abs{u}^2\Bigr)\abs{z - z_\infty}
    + \frac{5}{8}\abs{\theta - \theta_\infty}.
\]
Thus this subsequence converges to $(z_\infty, \theta_\infty)$ in $d_{g_{\Phi_{\R}}}$. Since the sequence is Cauchy, it converges to $(z_\infty, \theta_\infty)$ in $(\D \times \R, d_{g_{\Phi_{\R}}})$, finally proving completeness.
\end{proof}

\section{The Method in the Known Case: \texorpdfstring{$n = 2$}{(n = 2)}}\label{sec:n2}

In this section, we show how the method plays out in the known case $n = 2$ of minimal surfaces $\Sigma^2\subset\R^3$, solved by Nadirashvili in 1996, which is the linear model for Section~\ref{sec:perturb}. When $n = 2$, no rotational factor is present ($k = 0$), so $G_0 \equiv 0$ and \eqref{eq:dbar_eq} collapses to the linear Cauchy--Riemann equation $\db u = 0$ without any positivity constraint on $t_u$. Here we record the resulting direct proof of Nadirashvili's theorem \cite{Nad96} and explain its relationship to known constructions in $\R^3$.

For any holomorphic map $u = (a, b) : \D \to \C^2$, the quadratic map $F(u) = U - iV$ is holomorphic on $\D$, so $\partial_yU = \partial_xV$ and $\partial_xU + \partial_yV = 0$. The radial integral $X_u(z) = \Re\int_0^1 z F(u(sz))\dd s$ in \eqref{eq:radial} therefore satisfies $X_u(0) = 0$, $\partial_x X_u - i\partial_y X_u = F(u)$, and $\Delta X_u = 0$ on $\D$ by the calculation in the proof of Proposition~\ref{prop:geom}. By Lemma~\ref{lem:poly}(a), $\langle \partial_x X_u, \partial_y X_u\rangle_{\R} = 0$ and $\abs{\partial_x X_u} = \abs{\partial_y X_u} = \abs{u}^2$, so on $\{z \in \D : u(z) \ne 0\}$ the map $X_u: \D \to \R^3$ is a smooth conformal immersion with induced metric $g = \abs{u}^4\abs{dz}^2$ and trace of the second fundamental form $\operatorname{tr}_g \mathrm{II} = \langle\Delta X_u, \boldsymbol{\nu}\rangle_{\R}/\abs{u}^4 = 0$, hence minimal. If moreover $u \in C(\Db, \C^2)$ is holomorphic on $\D$, the final paragraph of the proof of Proposition~\ref{prop:geom} applies verbatim: $\theta \mapsto X_u(e^{i\theta})$ lies in $C^1(\Sph^1, \R^3)$ and \eqref{eq:radialspeed} holds.

\begin{theorem}\label{thm:n2}
There exists a complete smooth conformal minimal immersion $X : \D \to B_1(0) \subset \R^3$ with $X(0) = 0$ and $\abs{X(z)} \le 1/4$ on $\D$.
\end{theorem}

The inductive step simplifies Proposition~\ref{prop:step} in two ways. The perturbed pair $u + \Psi$ is already holomorphic, so neither the right inverse of Section~\ref{sec:inverse} nor a contraction mapping is needed, and zero removal reduces to the identity theorem.

\begin{proposition}\label{prop:step2d}
Let $u \in C(\Db, \C^2)$ be holomorphic on $\D$ with $\sup_{\Db}\abs{X_u} \le 1/4$. For every $\delta \in (0, 1/16]$, $r_* \in (0, 1)$, and $\eta > 0$, and every sufficiently large integer $N$ (depending on $u$, $\delta$, $r_*$, and $\eta$), there exists $u^+ \in C(\Db, \C^2)$ holomorphic on $\D$ such that, writing
\[
  A = \sqrt{\delta N}, \qquad
  \A_N = \Bigl\{z \in \D : 1 - \frac{1}{N} \le \abs{z} \le 1 - \tfrac{1}{2N}\Bigr\},
\]
one has
\begin{enumerate}
\item[(i)] $1 - \tfrac{1}{N} > r_*$ and $\sup_{\overline{D}_{r_*}}\abs{u^+ - u} < \eta$,
\item[(ii)] $\abs{X_{u^+}(z)}^2 \le \abs{X_u(z)}^2 + 10\delta^2$ for all $z \in \Db$,
\item[(iii)] $\abs{u^+(z)} \ge A/16$ on $\A_N$, and $u^+(z) \ne 0$ on $\overline{D}_{1 - \tfrac{1}{2N}}$.
\end{enumerate}
\end{proposition}

\begin{proof}
Set $B = 1 + \norm{u}_\infty \ge 1$. Since $\theta \mapsto X_u(e^{i\theta})$ lies in $C^1(\Sph^1, \R^3)$, let $\boldsymbol{\sigma} \in C^1(\Sph^1, \C^2)$ be given by Lemma~\ref{lem:dir} for this boundary curve and $\delta$, let $m$, $C_\sigma$, and $P_N$ be as in Lemma~\ref{lem:wave}, and take any integer $N$ large enough that
\begin{equation}\label{eq:Ncond2d}
  N \ge \frac{6 C_\sigma}{\delta},\qquad
  A \ge 32B,\qquad
  \frac{BA}{N} \le \delta^2,\qquad
  1 - \frac{1}{N} > r_*,\qquad
  2A r_*^{N - m} < \frac{\eta}{2}.
\end{equation}
Then $B^2/N \le BA/(32N) < \delta$. Set $\Psi = A P_N$ and $v = u + \Psi \in C(\Db, \C^2)$. Since $\Psi$ is a polynomial, $v$ is holomorphic on $\D$.

Define
\[
  Y(r e^{i\theta}) = \frac{A^2 r^{2N + 1}}{2N + 1}\Re\bigl(e^{i(2N + 1)\theta} F(\boldsymbol{\sigma}(\theta))\bigr),
  \qquad
  Z = X_v - X_u - Y.
\]
Exactly as in Step~2 of Proposition~\ref{prop:step}, $\abs{Y(r e^{i\theta})} \le \frac{\delta}{2} r^{2N+1}$, $\abs{\langle X_u(z), Y(z)\rangle_{\R}} \le \frac{3}{4}\delta^2$, and $\norm{X_\Psi - Y}_\infty \le \delta^2$. By \eqref{eq:Fcross} and Lemma~\ref{lem:wave}(a), at radius $s \in [0, 1]$,
\[
  \abs{F(u + \Psi) - F(u) - F(\Psi)} \le 2\sqrt{2}\,\abs{u}\,\abs{\Psi} \le 3BA\,s^{N - m}.
\]
Since $N \ge 2m$, we have $\int_0^1 s^{N - m}\dd s \le 2/N$, so \eqref{eq:Ncond2d} gives $\norm{Z}_\infty \le 6BA/N + \delta^2 \le 7\delta^2$. Because $\delta \le 1/16$,
\[
  2\abs{X_u} + 2\abs{Y} + \abs{Z} \le \tfrac{1}{2} + \delta + 7\delta^2 \le \tfrac{151}{256} < 1,
\]
and consequently
\[
  \abs{X_v}^2 - \abs{X_u}^2
  = 2\langle X_u, Y\rangle_{\R} + \abs{Y}^2 + \langle 2 X_u + 2 Y + Z,\, Z\rangle_{\R}
  \le \tfrac{7}{4}\delta^2 + 7\delta^2 < 9\delta^2.
\]
On $\A_N$, $\abs{z}^N \ge 1/4$ as before, so Lemma~\ref{lem:wave}(b), \eqref{eq:Ncond2d}, and $1 - \delta/3 > 7/8$ give
\[
  \abs{v(z)} \ge \abs{\Psi(z)} - \abs{u(z)} \ge \frac{7}{32} A - \frac{1}{32} A > \frac{A}{8}.
\]
On $\overline{D}_{r_*}$, $\abs{v - u} = \abs{\Psi} \le 2A r_*^{N - m} < \eta/2$.

Finally, write $v = (a, b)$ and set
\[
  \eta_0 = \min\Bigl\{\frac{\eta}{2},\; \frac{A}{16},\; \frac{\delta^2}{10 A}\Bigr\}.
\]
Since $\abs{v} \ge A/8 > 0$ on $\A_N$, at least one component is not identically zero on $\D$. If $a \not\equiv 0$, then by the identity theorem and compactness of $\overline{D}_{1 - \tfrac{1}{2N}}$, the zero set $S_0 = \{z \in \overline{D}_{1 - \tfrac{1}{2N}} : a(z) = 0\}$ is finite. Hence $-b(S_0) \subset \C$ is finite, so there exists $\zeta_0 \in \C \setminus (-b(S_0))$ with $0 < \abs{\zeta_0} < \eta_0$, and we set $u^+ = (a, b + \zeta_0) \in C(\Db, \C^2)$. Symmetrically, if $b \not\equiv 0$, we take $S_0 = \{z \in \overline{D}_{1 - \tfrac{1}{2N}} : b(z) = 0\}$, pick $\zeta_0 \in \C \setminus (-a(S_0))$ with $0 < \abs{\zeta_0} < \eta_0$, and set $u^+ = (a + \zeta_0, b)$.

In either case $u^+$ is holomorphic on $\D$, vanishes nowhere on $\overline{D}_{1 - \tfrac{1}{2N}}$, and satisfies $\norm{u^+ - v}_\infty = \abs{\zeta_0} < \eta_0$. Since $\norm{v}_\infty \le B + (1 + \delta/6) A < 2 A$, we have $\abs{u^+} + \abs{v} < 5 A$, so \eqref{eq:tdiff} and $5\sqrt{2} < 10$ give $\norm{X_{u^+} - X_v}_\infty < \delta^2$. Moreover,
\[
  \abs{X_{u^+}} + \abs{X_v} \le 2\abs{X_v} + \delta^2 \le \frac{1}{2} + \delta + 15\delta^2 < 1,
\]
whence $\abs{X_{u^+}}^2 - \abs{X_v}^2 = \langle X_{u^+} + X_v,\, X_{u^+} - X_v\rangle_{\R} \le \delta^2$ on $\Db$, yielding (i)--(iii).
\end{proof}

\begin{proof}[Proof of Theorem~\ref{thm:n2}]
Put $\delta_0 = 1/32$ and $\delta_j = \delta_0 / j$ ($j \ge 1$), so that
\[
  \sum_{j=1}^\infty \delta_j = \infty, \qquad
  \frac{1}{64} + 10\sum_{j=1}^\infty \delta_j^2 \le \frac{1}{64} + 20\delta_0^2 = \frac{9}{256} < \frac{1}{16}.
\]
Starting from $r_0 = 1/2$ and the constant holomorphic pair $u_0 = (1/4, 1/4)$, for which
\[
  X_{u_0}(x + iy) = \Bigl(0,\; -\frac{y}{8},\; \frac{x}{8}\Bigr), \qquad
  \sup_{\Db}\abs{X_{u_0}}^2 = \frac{1}{64},
\]
iterate Proposition~\ref{prop:step2d} with $r_* = r_{j-1}$, $N_j \ge 2^j$, and
\[
  \eta_j = 2^{-j-2}\min\left\{1,\; \min_{\overline{D}_{r_{j-1}}}\abs{u_{j-1}}\right\},
\]
setting $r_j = 1 - \tfrac{1}{2N_j} \nearrow 1$.

As in the proof of Theorem~\ref{thm:hovedsaetningen}, the $u_j$ converge locally uniformly on $\D$ to a limit $u: \D \to \C^2$ which is holomorphic on $\D$, vanishes nowhere on $\D$, and satisfies $\abs{u(z)} \ge \sqrt{\delta_j N_j}/32$ on $\A_{N_j}$, $X_u(0) = 0$, and $\abs{X_u} \le 1/4$ on $\D$. Thus $X = X_u: \D \to B_1(0) \subset \R^3$ is a smooth conformal minimal immersion with induced metric $g = \abs{u}^4\abs{dz}^2$. For any piecewise $C^1$ curve $\alpha : [0, 1] \to \D$ from $0$ to $z_*$ with $\abs{z_*} > r_L$, the stopping times $\tau_j^-, \tau_j^+$ of Theorem~\ref{thm:hovedsaetningen} give
\[
  \operatorname{Length}_g(\alpha)
  \ge \sum_{j=1}^L \int_{\tau_j^-}^{\tau_j^+} \abs{u(\alpha(\tau))}^2\abs{\alpha'(\tau)}\dd\tau
  \ge \sum_{j=1}^L \frac{\delta_j N_j}{1024}\frac{1}{2N_j}
  = \frac{1}{2048}\sum_{j=1}^L \delta_j,
\]
so $d_g(0, z_*) \ge \frac{1}{2048}\sum_{j=1}^L \delta_j$.

Now let $\{z_\ell\}_{\ell \ge 1}$ be a Cauchy sequence in $(\D, d_g)$. Since $\sup_{\ell \ge 1} d_g(0, z_\ell) < \infty$ and $\sum_{j=1}^\infty \delta_j = \infty$, we may pick $L \ge 1$ with
\[
  \frac{1}{2048}\sum_{j=1}^L \delta_j > \sup_{\ell \ge 1} d_g(0, z_\ell),
\]
confining the sequence to the compact disk $\overline{D}_{r_L}$. Hence it admits a subsequence converging in $\C$ to some $z_\infty \in \overline{D}_{r_L}$. For every $z \in \overline{D}_{r_L}$, joining $z$ to $z_\infty$ by the straight segment in $\overline{D}_{r_L}$ gives
\[
  d_g(z, z_\infty)
  \le \Bigl(\max_{\overline{D}_{r_L}}\abs{u}^2\Bigr)\abs{z - z_\infty}.
\]
Thus this subsequence converges to $z_\infty$ in $d_g$. Since $\{z_\ell\}_{\ell \ge 1}$ is Cauchy, it converges to $z_\infty$ in $(\D, d_g)$, proving completeness.
\end{proof}

Theorem~\ref{thm:n2} is due to Nadirashvili \cite{Nad96}. It relates to the two established complex-analytic approaches to the Calabi--Yau problem in $\R^3$ as follows:

\begin{enumerate}
\item \emph{Labyrinths and Runge approximation.} Jorge and Xavier \cite{JX80} combined the Weierstrass representation with Runge's theorem on a labyrinth of compact sets in $\D$ to obtain a complete minimal disk in a slab. In that case only one ambient coordinate is bounded. Nadirashvili \cite{Nad96} used these tools in an inductive scheme in a ball, in which each step perturbs the surface approximately orthogonally to its position vector, so that $\abs{X}^2$ increases by $O(\delta_j^2)$ while the intrinsic radius grows by an amount comparable to $\delta_j$. See also the exposition of Collin and Rosenberg \cite{CR99}, and the refinements to proper immersions in convex bodies by Mart\'in and Morales \cite{MM05} and to arbitrary topology by Ferrer, Mart\'in, and Meeks \cite{FMM12}. Proposition~\ref{prop:step2d} retains the summability scheme $\sum\delta_j = \infty$, $\sum\delta_j^2 < \infty$, but replaces the labyrinth and Runge's theorem by the single polynomial wave $\Psi = \sqrt{\delta N}\,P_N$, which is concentrated where $1 - \abs{z} = O(1/N)$.

\item[]

\item \emph{Riemann--Hilbert boundary value problems.} A second approach, developed by Alarc\'on and Forstneri\v c \cite{AF13, AF15} and by Alarc\'on, Drinovec Drnov\v sek, Forstneri\v c, and L\'opez \cite{ADFL15}, also avoids labyrinths. An approximate Riemann--Hilbert problem is solved along finitely many disjoint boundary arcs, none of which is a whole boundary component, and the local solutions are glued by means of holomorphic sprays (see \cite[Section~5]{AF19}). This works on every bordered Riemann surface, and it yields prescribed conformal structures, proper immersions into strictly convex domains, and Jordan curves as boundaries. On the disk the basic step is explicit: in the coordinates used here, \cite[Lemma~1, (10)]{AF15} adds to $u$ a ``wave'' $\sqrt{2N + 1}\,z^N q_0(z) v_0$ with a fixed direction $v_0 \in \C^2$ and a Laurent polynomial $q_0$ (generalized in \cite[(3.8)--(3.13)]{ADFL15}, where \cite[Lemma~4.2]{ADFL15} likewise combines quadratic radius control with linear intrinsic growth via approximately orthogonal boundary displacements). The perturbation $\Psi$ in our context plays a similar role with a variable direction $\boldsymbol{\sigma}(\theta)$, which Lemma~\ref{lem:dir} chooses so that a single polynomial perturbation acts simultaneously along the entire circle $\partial\D$.
\end{enumerate}

For $n \ge 3$, in Section~\ref{sec:perturb}, we used analogous polynomial perturbations $\Psi$, but adding $\Psi$ to a solution $u$ of \eqref{eq:dbar_eq} no longer yields a solution because $Q_k(u)$ depends nonlinearly on $u$. The weighted right inverse $\op$ and contraction-mapping argument in Proposition~\ref{prop:step} overcome this nonlinearity (playing a role analogous to the Cauchy-type corrections in \cite{CST09, DDK25}, adapted to the $\sqrt{\delta N}$ growth), while Lemma~\ref{lem:zeros} replaces the identity theorem for holomorphic functions.

\appendix
\refstepcounter{section}

\section*{Appendix. Proof of Lemma~\ref{lem:interior_Holder} on H{\"o}lder Regularity}\label{app:reg}

\addcontentsline{toc}{section}{Appendix}

We include an elementary, self-contained proof of this standard regularity result, so that it does not rely on external sources and is directly compatible with the Lean formalization using the current version of Mathlib. 

\begin{proof}[Proof of Lemma~\ref{lem:interior_Holder}]
Apart from \eqref{eq:cp}, the proof relies only on elementary calculus, starting with the inequality: if $a, b > 0$ and $0 \le c \le a + b$, then
\begin{equation}\label{eq:reg-kernel}
  \frac{c}{ab} \le 2c^{3/4}\bigl(a^{-7/4} + b^{-7/4}\bigr).
\end{equation}
Indeed, by symmetry we may assume $a \le b$. Then $c^{1/4} \le (2b)^{1/4} \le 2b^{1/4}$, and hence $\frac{c}{ab} \le 2c^{3/4}a^{-1}b^{-3/4} \le 2c^{3/4}a^{-7/4}$.

(a) We first bound the Cauchy transform. Let $g \in C_c(\C, \C^2)$ vanish outside $\D$, with $\abs{g} \le M$. For $z, z' \in \Db$ and $\zeta \in \D \setminus \{z, z'\}$, we have
\[
  \frac{1}{z - \zeta} - \frac{1}{z' - \zeta} = \frac{z' - z}{(z - \zeta)(z' - \zeta)},
\]
and \eqref{eq:reg-kernel} applies with $a = \abs{z - \zeta}$, $b = \abs{z' - \zeta}$, and $c = \abs{z - z'}$. Since $\D$ is contained in both $D_2(z)$ and $D_2(z')$, integrating in polar coordinates about $z$ and $z'$, with $2\int_0^2 s^{-3/4}\dd s = 2^{13/4}$, gives
\begin{equation}\label{eq:reg-cauchy}
  \abs{\Cc g(z) - \Cc g(z')} \le 2^{21/4}M\abs{z - z'}^{3/4}, \qquad
  \abs{\Cc g(z)} \le 4M
  \qquad (z, z' \in \Db).
\end{equation}

Now let $v, f$ be as in (a). Fix $\chi \in C_c^\infty(D_r)$ with $0 \le \chi \le 1$ and $\chi = 1$ on $\overline{D}_R$, chosen depending only on $R$ and $r$, and consider the maps
\[
  U = \chi v, \qquad g = \chi f + (\db\chi)v,
\]
extended by $0$ outside $D_r$. Both are continuous on $\C$ with compact support in $D_r$. We claim that
\begin{equation}\label{eq:reg-repr}
  U = \Cc g \qquad \text{on } \Db.
\end{equation}
For every $\psi \in C^\infty(\C)$, testing $\db v = f$ against $\chi\psi \in C_c^\infty(D_r)$ gives
\[
  -\int_\C U\,\db\psi\dd A
  = -\int_{D_r} v\,\db(\chi\psi)\dd A + \int_{D_r} (\db\chi)v\,\psi\dd A
  = \int_\C g\,\psi\dd A.
\]
Fix $\phi \in C_c^\infty(\D)$ with $\int_\C \phi\dd A = 1$, set $\phi_\eps(z) = \eps^{-2}\phi(z/\eps)$, and let $U_\eps = \phi_\eps * U$ and $g_\eps = \phi_\eps * g$, which for $0 < \eps < 1 - r$ lie in $C_c^\infty(\D, \C^2)$. Taking $\psi(\zeta) = \phi_\eps(z - \zeta)$ above shows that $\db U_\eps = g_\eps$, so $U_\eps = \Cc g_\eps$ by \eqref{eq:cp}. As $\eps \searrow 0$, $U_\eps \to U$ and $g_\eps \to g$ uniformly, and $\Cc g_\eps \to \Cc g$ uniformly on $\Db$ by the second bound in \eqref{eq:reg-cauchy}, applied to $g_\eps - g$. This proves \eqref{eq:reg-repr}.

Since $\chi = 1$ on $\overline{D}_R$, we conclude that $v = \Cc g$ on $\overline{D}_R$, where
\[
  \abs{g} \le \norm{f}_{L^\infty(D_r)} + \max\abs{\db\chi}\,\norm{v}_{L^\infty(D_r)}.
\]
Hence \eqref{eq:reg-cauchy} proves \eqref{eq:holder} with $C_{R,r} = 2^{21/4}(1 + \max\abs{\db\chi})$.

(b) For an integer $m \ge 0$, let $C^{m,3/4}_{\mathrm{loc}}(\D)$ be the space of $C^m$ maps on $\D$ whose partial derivatives of order $m$ are H\"older continuous with exponent $3/4$ on every $\overline{D}_R$, $0 < R < 1$. Since $C^1$ maps are Lipschitz on the convex sets $\overline{D}_R$, we have $C^{m+1}(\D) \subset C^{m,3/4}_{\mathrm{loc}}(\D)$. In Steps~1--3, $v, f \in C(\D, \C^2)$ are any maps with $\db v = f$ as distributions. By (a), applied with the radii $R < (1 + R)/2$, we always have $v \in C^{0,3/4}_{\mathrm{loc}}(\D)$.

\emph{Step 1: If $f \in C^{0,3/4}_{\mathrm{loc}}(\D)$, then $v \in C^1(\D)$.} Fix $R \in (0, 1)$ and put $\eps = (1 - R)/4$, so that $R + 3\eps < 1$. For $a \in \C$ with $\abs{a} \le \eps$, the difference $w_a(z) = v(z + a) - v(z)$ satisfies $\db w_a = f(\cdot + a) - f$ as distributions on $D_{R+2\eps}$. Since $v$ and $f$ are H\"older continuous with exponent $3/4$ on $\overline{D}_{R+3\eps}$, both $w_a$ and $f(\cdot + a) - f$ are bounded by $C_1\abs{a}^{3/4}$ on $D_{R+2\eps}$, with $C_1$ independent of $a$. Applying (a) to $w_a$ with the radii $R + \eps < R + 2\eps$ therefore gives a constant $C_2$, independent of $a$, such that
\begin{equation}\label{eq:reg-second}
  \abs{v(z + 2a) - 2v(z + a) + v(z)} = \abs{w_a(z + a) - w_a(z)} \le C_2\abs{a}^{3/2}
  \qquad (z \in \overline{D}_R,\; \abs{a} \le \eps).
\end{equation}
Let $e \in \{1, i\}$, $h_n = 2^{-n}\eps$, and $q_n(z) = h_n^{-1}\bigl(v(z + h_n e) - v(z)\bigr)$ for $n \ge 0$. By \eqref{eq:reg-second} with $a = h_{n+1} e$, and since $h_n = 2h_{n+1}$,
\[
  \abs{q_n(z) - q_{n+1}(z)} = \frac{\abs{v(z + 2a) - 2v(z + a) + v(z)}}{2h_{n+1}} \le \frac{C_2}{2}h_{n+1}^{1/2}
  \qquad (z \in \overline{D}_R).
\]
The right-hand side is summable in $n$, so $q_n$ converges uniformly on $\overline{D}_R$ to a continuous map $q$. If $z$ and $z + s e$ lie in $D_R$ ($s \in \R$), then
\[
  \int_0^s q_n(z + \tau e)\dd\tau
  = \frac{1}{h_n}\int_s^{s + h_n} v(z + \tau e)\dd\tau - \frac{1}{h_n}\int_0^{h_n} v(z + \tau e)\dd\tau,
\]
and letting $n \to \infty$ yields $\int_0^s q(z + \tau e)\dd\tau = v(z + s e) - v(z)$. Hence $v$ has the continuous partial derivative $q$ in the direction $e$ on $D_R$. Since this holds for $e = 1$ and $e = i$, and $R \in (0, 1)$ is arbitrary, $v \in C^1(\D)$.

\emph{Step 2: If $v, f \in C^1(\D)$ and $\partial \in \{\partial_x, \partial_y\}$, then $\db(\partial v) = \partial f$ as distributions.} For $\varphi \in C_c^\infty(\D)$, integrating by parts twice and testing $\db v = f$ against $\partial\varphi$ in between gives
\[
  -\int_{\D} \partial v\,\db\varphi\dd A = \int_{\D} v\,\db(\partial\varphi)\dd A = -\int_{\D} f\,\partial\varphi\dd A = \int_{\D} \partial f\,\varphi\dd A.
\]

\emph{Step 3: For every $m \ge 0$, $f \in C^m(\D)$ implies $v \in C^{m,3/4}_{\mathrm{loc}}(\D)$, and $f \in C^{m,3/4}_{\mathrm{loc}}(\D)$ implies $v \in C^{m+1}(\D)$.} For $m = 0$, the first implication was noted above, and the second is Step~1. Suppose both hold for some $m$, and let $f \in C^{m+1}(\D)$ (respectively, $f \in C^{m+1,3/4}_{\mathrm{loc}}(\D)$). Then $f \in C^1(\D) \subset C^{0,3/4}_{\mathrm{loc}}(\D)$, so $v \in C^1(\D)$ by Step~1. By Step~2, the implications for $m$ apply to $\partial_x v$ and $\partial_y v$, which therefore lie in $C^{m,3/4}_{\mathrm{loc}}(\D)$ (respectively, in $C^{m+1}(\D)$). This is the claim for $m + 1$.

\emph{Step 4:} Let now $u \in C(\D, \C^2)$ solve \eqref{eq:dbar_eq}, and let $\mathcal{X}$ be one of the spaces $C^m(\D)$ or $C^{m,3/4}_{\mathrm{loc}}(\D)$, $m \ge 0$. We claim that $u \in \mathcal{X}$ implies $Q_k(u) \in \mathcal{X}$. Since $\mathcal{X}$ is closed under sums, products, and complex conjugation, $G_k(u)$ and the third component $F_3(u) = 2ab$ lie in $\mathcal{X}$. Differentiating under the integral sign in
\[
  t_u(z) = 1 + \Re\Bigl(z\int_0^1 F_3\bigl(u(sz)\bigr)\dd s\Bigr)
\]
and using $\abs{sz - sz'} = s\abs{z - z'} \le \abs{z - z'}$ shows $t_u \in \mathcal{X}$. Since $t_u > 0$ on $\D$, it follows that $Q_k(u) = G_k(u)/t_u \in \mathcal{X}$.

We now show by induction that $u \in C^m(\D)$ for every $m \ge 0$. For $m = 0$, this holds by assumption. Suppose that $u \in C^m(\D)$ for some $m \ge 0$. Then $Q_k(u) \in C^m(\D)$, so $u \in C^{m,3/4}_{\mathrm{loc}}(\D)$ by Step~3. Hence $Q_k(u) \in C^{m,3/4}_{\mathrm{loc}}(\D)$, and so $u \in C^{m+1}(\D)$, again by the above Step~3. This completes the induction, and $u \in C^\infty(\D, \C^2)$.
\end{proof}

\end{document}